\documentclass[opre,sglanonrev]{informs4}
\usepackage{eqndefns-left} 
\RequirePackage{tgtermes}
\RequirePackage{newtxtext}
\RequirePackage{newtxmath}
\RequirePackage{bm}
\RequirePackage{endnotes}

\OneAndAHalfSpacedXII 

\usepackage{longtable}
\usepackage{booktabs}
\usepackage{algorithm}
\usepackage{algpseudocode}
\usepackage{tikz}
\usepackage{hyperref}
\usepackage{amsmath, amssymb}
\usepackage{xspace}
\usepackage{fix-cm}   

\usepackage{natbib}
\bibpunct[, ]{(}{)}{,}{a}{}{,}%
\def\bibfont{\small}%

\EquationsNumberedThrough    
\TheoremsNumberedThrough     
\ECRepeatTheorems  %
\MANUSCRIPTNO{}
\usepackage{amsmath}
\usepackage{amssymb}
\usepackage{amsfonts}
\usepackage{mathtools}
\usepackage{physics2}
\usephysicsmodule{ab}
\usephysicsmodule{xmat} 

\newcommand{\R}{\mathbb{R}}

\newcommand{\bestregret}[1]{\textbf{#1}}

\NewDocumentCommand{\expec}{e{_^}}{%
    \mathbb{E}%
    \IfNoValueF{#1}{_{#1}}%
    \IfNoValueF{#2}{^{#2}}%
    \ab
}
\NewDocumentCommand{\expectwo}{e{_^}m}{%
    \mathbb{E}%
    \IfNoValueF{#1}{_{#1}}%
    \IfNoValueF{#2}{^{#2}}%
    \bab{\pab{#3}^2}
}
\NewDocumentCommand{\conde}{e{_^}mm}{%
    \mathbb{E}%
    \IfNoValueF{#1}{_{#1}}%
    \IfNoValueF{#2}{^{#2}}%
    \bab{#3\mid #4}
}
\NewDocumentCommand{\normal}{e{_}}{
    \mathcal{N}
    \IfNoValueF{#1}{_{#1}}
    \ab
}

\newcommand{\1}{\mathbf 1}

\DeclareMathOperator{\proxaux}{prox}
\NewDocumentCommand{\prox}{e{_}}{%
    \proxaux%
    \IfNoValueF{#1}{_{#1}}%
    \ab
}

\newif\ifshowcomments
\showcommentstrue                 

\definecolor{addgreen}{RGB}{0,110,0}
\newif\ifshoweditmarkup
\showeditmarkuptrue
\def\editflagN{N}\def\editflagO{O}
\newcommand{\editpick}[3]{%
  \def\editflag{#1}%
  \ifx\editflag\editflagN #3%
  \else\ifx\editflag\editflagO #2%
  \else\ifshoweditmarkup
    \if\relax\detokenize{#2}\relax\else{\color{red}\textbf{remove:}~#2}\fi
    \if\relax\detokenize{#3}\relax\else{\color{addgreen}\textbf{add:}~#3}\fi
  \else #3%
  \fi\fi\fi}

\DeclareMathOperator{\diag}{diag}

\newcommand{\mch}{\mathcal{H}}
\newcommand{\mcf}{\mathcal{F}}

\renewcommand{\d}{\mathrm{d}}
\newcommand{\nmse}{\textsc{NormalizedMSE}\xspace}

\begin{document}

\RUNAUTHOR{Garg and Li}

\TITLE{Learning to Allocate: What Should We Predict?}
\RUNTITLE{Learning to Allocate}

\ARTICLEAUTHORS{%
  \AUTHOR{Anvit Garg}
  \AFF{Department of Statistics, Harvard University, Cambridge, MA, USA}
  \AUTHOR{Michael Lingzhi Li}
  \AFF{Department of Technology and Operations Management, Harvard University, Boston, MA, USA}
}

\ABSTRACT{
Organizations increasingly rely on predictive models to estimate uncertain rewards and resource requirements when allocating scarce resources. As resource availability and operational objectives change, the same predictive models often need to support different allocation decisions. We study what these models should predict to achieve strong allocation performance across a broad class of allocation problems with potentially nonlinear objectives. We establish that optimal allocations admit a common threshold structure determined by the relative composition of conditional expected outcomes. We use this structure to characterize the loss of allocation opportunities arising from information garbling and derive a family of supervised learning losses whose excess risk measures the resulting loss of predictive information. In particular, we develop Normalized Mean Squared Error (\nmse), whose excess risk bounds downstream allocation regret across this class of problems. The loss can be minimized using conventional supervised learning methods without specifying or solving the downstream allocation problem during training. When the allocation problem is known, we further develop a procedure to select the normalization and improve allocation performance without training additional predictive models. Across six synthetic allocation settings, \nmse reduces regret by up to 67\% relative to conventional MSE and achieves the best overall performance among the methods considered, including specialized decision-focused learning methods. In a retrospective ICU allocation study using 94,444 ICU stays, a single predictive model trained using \nmse matches the best decision-focused model selected in hindsight and achieves lower average regret than decision-focused models trained for each of nine operating regimes, while selecting the normalization yields the lowest regret in all nine.
}%

\FUNDING{This research was supported by [ANONYMIZED].}

\KEYWORDS{predict-then-optimize; decision-focused learning; resource allocation; threshold policies; fractional knapsack}

\maketitle
\section{Introduction}
\label{sec:introduction}

Resource allocation is a fundamental problem in operations research, with applications across healthcare, supply chain management, and public services. Organizations increasingly use predictive models to estimate uncertain rewards and resource requirements before allocating limited resources among competing opportunities. This has given rise to the \emph{predict-then-optimize} paradigm, in which predictions serve as inputs to downstream optimization problems. Traditionally, these models are trained to minimize statistical prediction errors, such as mean squared error (MSE). However, prediction accuracy need not translate into better allocation decisions because the operational consequences of errors depend on how they affect the relative attractiveness of competing opportunities. This discrepancy has motivated a growing literature on decision-focused learning, which incorporates downstream optimization objectives into model training \citep[e.g.][]{elmachtoub2022smart,wilder2019QPTL,Mandi2024DecisionFocusedLearning}.

While decision-focused learning can improve performance for a given optimization problem, the same predictions may need to support decisions under different operational conditions. Consider a hospital allocating beds among patients with uncertain clinical benefits and lengths of stay. When beds are plentiful, most patients can be admitted, whereas tighter capacity requires prioritizing patients who generate the greatest clinical benefit relative to their expected resource consumption. The information needed to distinguish patients remains relevant across these settings, although its operational value changes with capacity. Training a model for one particular allocation problem may therefore limit its usefulness when resource constraints or operational objectives change. This raises a natural question: \emph{Can we train predictive models to support effective resource allocation across different operational environments without repeatedly tailoring the learning objective to each allocation problem?}

We study this question for a broad class of \emph{generalized allocation problems} (GAPs), encompassing fractional knapsack and problems with nonlinear aggregate objectives and multiple rewards and resources. We establish that optimal allocations across these problems share a common threshold structure determined by the relative composition of conditional expected outcomes. Leveraging this structure, we characterize the value of predictive information through the set of aggregate outcomes attainable using a predictive model. We show that garbling predictive information contracts this set and characterize such garbling through martingale contractions of normalized conditional expected outcomes. This allows us to quantify the loss of allocation opportunities arising from information loss independently of any particular allocation problem.

We exploit this characterization to derive a family of supervised learning losses whose excess risks measure the loss of allocation information for calibrated predictors. In particular, we develop a prediction loss called \emph{Normalized Mean Squared Error} (\nmse):
\[
\ell_{\mathrm{NMSE}}(y,\tilde a)=(w^\top y)\left\|\frac{y}{w^\top y}-\frac{\tilde a}{w^\top\tilde a}\right\|_2^2,
\]
where $y$ and $\tilde a$ are the observed and predicted reward-resource vectors, and $w$ is a positive normalization vector. \nmse measures errors in relative reward-resource compositions while accounting for their contribution to aggregate outcomes. We show that its excess risk bounds downstream allocation regret across GAPs under suitable regularity conditions, with stronger guarantees when relatively few items lie near the allocation threshold. As \nmse depends only on observed outcomes and predictions, it can be minimized using conventional supervised learning methods without specifying or solving the downstream allocation problem. When the allocation problem is known, we further develop a procedure that exploits its structure to select the normalization prior to model training.

Our computational experiments demonstrate that changing the prediction objective alone can eliminate a substantial fraction of downstream allocation regret and outperform decision-focused learning methods. Across six synthetic allocation settings, \nmse reduces regret by up to 67\% relative to conventional MSE and achieves the strongest overall performance among the methods considered. With either uniform or selected normalization, \nmse achieves regret within a factor of 1.5 of the best applicable method in 89\% of repetitions and within a factor of 2 in 95\% of repetitions, more frequently than any competing method. We further evaluate \nmse in a retrospective ICU allocation benchmark constructed from 94,444 ICU stays in MIMIC-IV, where admission decisions involve a nonlinear trade-off between clinical value and congestion arising from patients' lengths of stay. Across nine operating regimes, a single predictive model trained using \nmse with uniform normalization matches the best single decision-focused model selected in hindsight and achieves lower average regret than decision-focused models trained specifically for each regime. When the operating regime is known, selecting the normalization further improves allocation performance, achieving the lowest regret among competing methods in all nine regimes. These results demonstrate that a common prediction objective can achieve superior allocation performance to specialized decision-focused learning methods while retaining the flexibility to deploy the same predictive model across different operational environments.

\subsection*{Literature Review}

Our work contributes to the growing literature on predict-then-optimize and decision-focused learning, which studies how predictive models can be trained to improve downstream optimization outcomes. A central approach incorporates the structure of a particular optimization problem into the training objective. \citet{elmachtoub2022smart} develop SPO+, a convex surrogate for decision regret in linear optimization, while \citet{wilder2019QPTL} introduce a differentiable approximation to combinatorial optimization through quadratic regularization. Other work avoids differentiating through the optimization problem during training, instead solving it repeatedly to construct the training objective. \citet{shah2022_lodl} propose learning local surrogate losses that approximate decision regret, while \citet{paulson2025dual} use dual information to construct decision-aware learning objectives with less frequent optimization calls. \citet{chung2026_daml} study decision-aware learning for the allocation of essential medicines, demonstrating the operational value of aligning predictive models with downstream decisions. Broader reviews are provided by \citet{Mandi2024DecisionFocusedLearning,sadana2025survey}.

These approaches generally construct prediction objectives with reference to a specified downstream optimization problem. Our work considers settings in which the same predictive model must support allocation decisions \textit{across different objectives and resource constraints}. We characterize the information that predictive models preserve about the underlying allocation opportunities and use this characterization to construct a common prediction objective.

Our analysis is also related to the literature on statistical guarantees for plug-in optimization policies. \citet{hu2022fast} establish fast regret rates for contextual linear optimization under suitable regularity conditions, showing that estimating conditional means and subsequently optimizing can achieve favorable decision performance. Related margin conditions arise in statistical classification, where prediction errors have limited consequences when observations lie sufficiently far from decision boundaries \citep{mammen1999smooth,audibert2007fast}. We extend this perspective to generalized allocation problems, where decision boundaries depend on the relative composition of predicted rewards and resources.

Finally, our information ordering builds on the Blackwell comparison of experiments \citep{Blackwell1953,Kamenica2019} and the martingale characterization of convex order \citep{strassen_existence_1965,Ruschendorf2013}, which we extend to the vector-valued reward-resource primitives of allocation problems.

\subsection*{Contributions}

Our first contribution is to establish a general connection between the information preserved by predictive models and their value for resource allocation. We introduce a class of generalized allocation problems (GAPs) and establish a threshold characterization of optimal allocations that applies even under nonlinear objectives. Building on this common allocation structure, we show that garbling predictive information contracts the set of attainable aggregate outcomes, providing an ordering of predictive models that holds across different allocation problems. We further characterize this ordering through martingale contractions of normalized reward-resource slopes, identifying the information that determines the relative value of predictive models for resource allocation.

Our second contribution is to translate this information-theoretic characterization into computationally tractable prediction objectives with guarantees on downstream allocation performance. We establish a connection between the martingale ordering of predictive models and a family of Bregman prediction losses, from which we derive Normalized Mean Squared Error (\nmse) as a quadratic objective that can be estimated directly from observed outcomes. We show that \nmse respects the information ordering of calibrated predictors and establish regret bounds that connect excess prediction risk to downstream allocation performance, with stronger guarantees under a margin condition. Furthermore, we show how information about the downstream allocation problem can be exploited to select the normalization without having to train a predictive model for each candidate normalization.

Our third contribution is to demonstrate that a common prediction objective can outperform decision-focused learning methods that tailor their training objectives to individual allocation problems. Through synthetic experiments and a retrospective ICU allocation application, we establish the benefits of \nmse across a range of allocation problems, including those for which existing decision-focused learning methods are inapplicable. These results have important implications for organizations operating under changing resource constraints, where training and maintaining separate predictive models for every operational environment can be costly. By changing the prediction loss alone, organizations can improve allocation performance while retaining their existing supervised learning infrastructure.

\section{Generalized Allocation Problems and the Structure of Optimal Decisions}
\label{sec:resource_setting}

\subsection{Generalized Allocation Problems}
\label{subsec:deci_env}

Consider a decision-maker allocating limited resources among a population of heterogeneous items, such as patients considered for hospital admission or customers eligible for an intervention. Each item has observable characteristics that inform the allocation decision, while the rewards and resource requirements associated with serving the item may be uncertain. The decision-maker must determine which items to serve using the information available before these outcomes are realized, with the objective of maximizing aggregate operational performance. We develop a general formulation that captures these allocation decisions while allowing operational objectives and resource constraints to vary.

Formally, let $(\Omega,\mcf,\mu)$ be a probability space, and let $X\in\R^p$ denote the observed characteristics of an item. Serving an item generates a reward vector $Y_r\in L^1(\mu;\R_+^{d_r})$ and consumes a resource vector $Y_c\in L^1(\mu;\R_+^{d_c})$. We write $Y=(Y_r,Y_c)\in L^1(\mu;\R_+^d)$, where $d=d_r+d_c$. The decision-maker selects an allocation policy $h:\R^p\to[0,1]$, where $h(x)$ represents the probability that an item with characteristics $x$ is served, or the fraction of the item that is allocated. This formulation accommodates deterministic selection decisions as well as fractional or randomized allocations, with the set of admissible policies given by
\[
\mch:=\{h:\R^p\to[0,1]\colon h\text{ is Borel measurable}\}.
\]
For a given policy $h$, the expected aggregate rewards and resource consumption are
\begin{equation}
\label{eq:gap_aggregates}
Z_r(h):=\expec[h(X)Y_r],\qquad Z_c(h):=\expec[h(X)Y_c].
\end{equation}
We also write $Z_Y(h):=(Z_r(h),Z_c(h))=\expec[h(X)Y]$. The decision-maker evaluates the aggregate rewards through an objective function $f$, subject to a set $B$ of admissible aggregate resource levels. Different choices of $f$ and $B$ represent different operational environments, allowing the same underlying reward-resource outcomes to support different allocation problems.

The dependence of operational performance on aggregate outcomes can take different forms. In a conventional capacity allocation problem, the objective may be linear in total rewards, with resource scarcity represented through an explicit capacity constraint. In other settings, the value of an allocation depends nonlinearly on aggregate resource consumption, as when admitting additional patients to a hospital increases congestion and prevents subsequent patients from receiving care (Example~\ref{ex:queue}). To accommodate these settings, we allow general nonlinear objectives subject to a monotonicity condition on aggregate performance.

Specifically, let $P_1\subseteq\R^{d_r}$ and $P_2\subseteq\R^{d_c}$ be proper cones, where a cone is \emph{proper} if it is closed, convex, pointed, and has nonempty interior. We say that $f$ is $P_1$-increasing if $f(z+p)\ge f(z)$ for every $p\in P_1$, and that $B$ is $P_2$-downward if $z\in B$ implies $z-p\in B$ for every $p\in P_2$. The cones specify the directions in which aggregate performance improves and resource requirements become less restrictive. For conventional rewards and resources, they correspond to the nonnegative orthants, so that increasing aggregate rewards improves the objective and reducing resource consumption preserves feasibility. These conditions lead to the following class of allocation problems.

\begin{definition}[Generalized Allocation Problem (GAP)]
\label{defn:hpp}
Let $f:\R^{d_r}\to\R\cup\{-\infty\}$ be upper semicontinuous and $P_1$-increasing, and let $B\subseteq\R^{d_c}$ be nonempty, closed, and $P_2$-downward. A generalized allocation problem is
\begin{equation}
\label{eq:gap_problem}
\begin{aligned}
V_{f,B}(Y):=\max_{h\in\mch}\quad & f\bigl(Z_r(h)\bigr)\\
\text{s.t.}\quad & Z_c(h)\in B.
\end{aligned}
\end{equation}
When the objective and feasible set are clear, we write $V(Y)$ for the optimal value and $V(Y;h)$ for the value obtained under a feasible policy $h$. Coordinates and constraints that are absent from an application are omitted from the formulation.
\end{definition}

We illustrate the formulation through two examples that will recur throughout the paper. The first considers a classical capacity allocation problem, while the second incorporates congestion directly into the objective.

\begin{example}[Fractional knapsack]
\label{ex:frac_knapsack}
Consider a decision-maker selecting items with uncertain values $Y_r\ge0$ and resource requirements $Y_c\ge0$, subject to a capacity $b\ge0$. Taking $f(z)=z$ and $B=(-\infty,b]$ gives
\begin{equation}
\label{eq:knapsack_example}
\max_{h\in\mch}\ \expec[h(X)Y_r]
\qquad\text{s.t.}\qquad \expec[h(X)Y_c]\le b.
\end{equation}
For a finite collection of $n$ items, taking $X$ to identify each item and multiplying the expected aggregates and capacity by $n$ recovers the classical fractional knapsack formulation. The optimal allocation prioritizes items according to their expected rewards relative to their resource requirements, with the available capacity determining the cutoff for selecting items. As capacity changes, the decision-maker may serve different subsets of the population even though their underlying expected outcomes remain unchanged.
\end{example}

\begin{example}[ICU admission control]
\label{ex:queue}
Consider an intensive care unit with $N$ beds and no waiting room. Patients arrive according to a Poisson process with rate $\Lambda>0$, and their clinical benefit $Y_{\mathrm{util}}$ and length of stay $Y_{\mathrm{los}}$ are uncertain at admission. The hospital uses a policy $h(X)$ to determine which arriving patients are eligible for admission, with eligible patients potentially blocked when all beds are occupied. Assuming independent patient characteristics and service times across arrivals, the resulting admission process induces an $M/G/N/N$ loss system with offered load $\Lambda\expec[h(X)Y_{\mathrm{los}}]$. The stationary blocking probability is given by the Erlang loss formula
\[
\operatorname{ErlB}(N,z):=\frac{z^N/N!}{\sum_{k=0}^N z^k/k!}.
\]
The expected clinical benefit per arrival, accounting for blocking, can therefore be expressed as
\begin{equation}
\label{eq:icu_example}
f(z_1,z_2)=(z_1)_+\bigl[1-\operatorname{ErlB}\bigl(N,(z_2)_+\bigr)\bigr],
\end{equation}
where $z_1=\expec[h(X)Y_{\mathrm{util}}]$, $z_2=\Lambda\expec[h(X)Y_{\mathrm{los}}]$, and $(z)_+:=\max\{z,0\}$. The positive parts extend $f$ to all of $\R^2$ and are inactive for nonnegative outcomes. This is a GAP with aggregate outcomes generated by $Y_r=(Y_{\mathrm{util}},\Lambda Y_{\mathrm{los}})$ and no separate resource constraint. The objective increases with aggregate clinical benefit and decreases with congestion, corresponding to the cone $P_1=\R_+\times(-\R_+)$. The hospital must therefore account for the congestion imposed by additional admissions when determining which patients to serve, since admitting a patient can reduce the probability that beds remain available for subsequent arrivals.
\end{example}

Both examples evaluate heterogeneous items through uncertain rewards and resource requirements; we next ask which information about these outcomes optimal allocation requires.

\subsection{Information Required for Optimal Allocation}
\label{subsec:gap_decision_structure}

The allocation policy is determined using the observed characteristics $X$, while the rewards and resource requirements $Y$ remain uncertain at the time of the decision. Since every admissible policy is a function of $X$, its expected aggregate outcomes depend on the distribution of $Y$ through the conditional mean vector
\begin{equation}
\label{eq:gap_cond_mean}
A(X):=\expec[Y\mid X]=\bigl(A_r(X),A_c(X)\bigr).
\end{equation}
Indeed, replacing the uncertain outcomes with their conditional expectations preserves the aggregate rewards and resource consumption generated by any allocation policy. This gives the following sufficiency result.

\begin{lemma}[Sufficiency of conditional means]
\label{lem:suff_cond_mean}
For every $h\in\mch$,
\begin{equation}
\label{eq:cond_mean_suff}
Z_Y(h)=\expec[h(X)Y]=\expec[h(X)A(X)]=:Z_A(h).
\end{equation}
Consequently, two outcome distributions with the same conditional mean given $X$ induce identical aggregate outcomes for every admissible policy, and hence the same GAP optimal values and optimal policies.
\end{lemma}

Lemma~\ref{lem:suff_cond_mean} establishes that the conditional expected rewards and resource requirements contain all the outcome information needed to solve a GAP. The result follows from iterated expectations and continues to hold for nonlinear objectives, since the objective is evaluated using expected aggregate outcomes. This identifies the full-information conditional mean vector as a common benchmark for predictive models intended to support resource allocation.

The sufficiency of conditional means provides a useful starting point for prediction, but their operational importance depends on how they enter the allocation decision. In fractional knapsack, an item is served when its expected reward exceeds the opportunity cost of the resources it consumes; in ICU admission control, the comparison must also account for the congestion an admission creates. Both problems thus compare expected rewards and resource requirements under coefficients induced by the operational environment. We establish that this structure extends to the general GAP formulation, including problems with nonlinear aggregate objectives.

To characterize these comparisons, define the dual of a cone as 
\begin{equation}
\label{eq:dual_cone}
P^\star:=\{v\in\R^d:v^\top p\ge0\ \text{for all }p\in P\}.
\end{equation}
Note that for $P:=P_1\times(-P_2)$, we have $P^\star = P_1^\star\times(-P_2^\star)$.
The dual cone contains the linear trade-offs that are consistent with improvements in aggregate performance, assigning nonnegative value to favorable changes in rewards and resource consumption. The following lemma shows that an optimal GAP policy can be characterized through one such trade-off applied to the conditional mean vectors of individual items.

\begin{lemma}[Threshold structure of optimal GAP policies]
\label{lem:threshold}
Under the conditions of Definition~\ref{defn:hpp}, every feasible GAP with a finite optimal value admits an optimal policy $h_\star$ and vectors $t_\star\in P_1^\star$, $\lambda_\star\in P_2^\star$, with $(t_\star,\lambda_\star)\ne(0,0)$, such that
\begin{equation}
\label{eq:hpp_threshold}
\1[t_\star^\top A_r>\lambda_\star^\top A_c]\le h_\star\le\1[t_\star^\top A_r\ge\lambda_\star^\top A_c]\quad\mu\text{-a.s.}
\end{equation}
\end{lemma}

Lemma~\ref{lem:threshold} establishes that even under nonlinear aggregate objectives, optimal allocation policies compare the weighted conditional expected rewards and resource requirements of individual items, with the weights determined by the objective and constraints. The proof, provided in Appendix~\ref{apdx:proof_threshold}, obtains this characterization through a supporting hyperplane of the set of attainable aggregate outcomes.

An important implication of Lemma~\ref{lem:threshold} is that, for a given threshold, allocation decisions depend on the relative composition of an item's conditional expected outcomes, while the magnitude of these outcomes determines the item's contribution to aggregate performance. For example, two items with proportional conditional mean vectors lie on the same side of every allocation threshold. As the operational environment changes, different thresholds become relevant, and distinctions between items that were previously inconsequential may determine which items are selected. A predictive model intended to support multiple GAPs must therefore preserve these distinctions across different reward-resource trade-offs.

To evaluate this information across GAPs, we consider the aggregate outcomes attainable through all admissible allocation policies. For the full-information conditional mean vector $A$, define the \emph{attainable allocation set}
\begin{equation}
\label{eq:attainable_allocation_set}
\mathcal Z(A):=\bigl\{\expec[h(X)A(X)]:h\in\mch\bigr\}.
\end{equation}
The set contains every aggregate reward-resource combination that the decision-maker can generate using the information available in $A$. It is convex because allocation policies can be mixed, and compact because the outcome vectors are integrable and policies bounded. Each GAP selects an optimal outcome from this set according to its objective and resource constraints, so the same attainable set supports different allocation decisions as the operational environment changes.

A predictive model that preserves more information about heterogeneous items may allow the decision-maker to distinguish opportunities that another model treats identically, expanding the allocations available under different reward-resource trade-offs. This suggests comparing predictive models through the attainable allocation sets associated with their predictions, since such a comparison captures their value across operational environments through a common mathematical object. In Section~\ref{sec:main_results}, we formalize this relationship using information garbling and characterize how reduction in predictive information affects $\mathcal Z(A)$.

\section{The Value of Predictive Information}
\label{sec:main_results}

\subsection{Comparing Predictive Models Through Allocation Opportunities}
\label{subsec:operational_comparison}

Consider a decision-maker who uses a predictive model to estimate the rewards and resource requirements of individual items before determining their allocation. The model may provide direct predictions of these quantities or construct a representation of the observed characteristics from which allocation decisions are made. In either case, the information contained in the model's output determines which items the decision-maker can distinguish and, consequently, which allocation policies can be implemented. Comparing two models under a single allocation problem would therefore capture only part of the allocation opportunities supported by their predictions.

To characterize these opportunities, let $T=T(X)$ denote the output of a predictive model, which may be an arbitrary representation of the observed features. The decision-maker uses $T$ to select an allocation policy $g(T)\in[0,1]$, while the resulting aggregate rewards and resource consumption depend on the underlying outcomes $Y$. Since the policy is determined by $T$, iterated expectations give
\begin{equation}
\label{eq:signal_cond_mean}
\expec[g(T)Y]=\expec[g(T)A_T],
\qquad A_T:=\expec[Y\mid T].
\end{equation}
Thus, the conditional mean vector $A_T$ summarizes the outcome information contained in $T$ that is relevant to allocation. In fact, every aggregate outcome attainable using $T$ can also be attained using $A_T$. For any policy $g(T)$, consider the policy $\bar g(A_T):=\expec[g(T)\mid A_T]$, which satisfies
\[
\expec[\bar g(A_T)A_T]=\expec[g(T)A_T].
\]
Conversely, every policy based on $A_T$ can be implemented using $T$, since $A_T$ is determined by $T$. Therefore, $T$ and $A_T$ support identical sets of aggregate outcomes, allowing us to represent the allocation information contained in any predictive model through its conditional expected rewards and resource requirements.

Following~\eqref{eq:attainable_allocation_set}, we define the attainable allocation set of a predictive model $T$ by $\mathcal Z(T):=\mathcal Z(A_T)$. This set contains all aggregate reward-resource outcomes that the decision-maker can generate using policies based on the model's output. Since every GAP selects an optimal outcome from its attainable set according to the prevailing objective and resource constraints, a model that supports a larger attainable set can reproduce the allocations available under a model with fewer opportunities. We formalize this comparison by saying that $T_1$ \emph{operationally dominates} $T_2$ if
\begin{equation}
\label{eq:operational_dominance}
\mathcal Z(T_2)\subseteq\mathcal Z(T_1).
\end{equation}
Operational dominance implies that every aggregate outcome attainable using $T_2$ can also be attained using $T_1$, so the optimal value under $T_1$ is weakly greater for every GAP defined on the same underlying outcomes.

The attainable-set comparison can be characterized more explicitly using the threshold structure of optimal GAP policies. Recall that Lemma~\ref{lem:threshold} expresses optimal allocations through linear comparisons of expected rewards and resource requirements. 
For a given primitive $A$, the maximum aggregate outcome under any such comparison is captured by the support function of $\mathcal Z(A)$. 
Specifically, for $q\in\R^d$, define
\begin{equation}
\label{eq:allocation_support}
S_A(q):=\sup_{z\in\mathcal Z(A)}q^\top z
=\sup_{h\in\mch}\expec[h(X)q^\top A(X)]
=\expec[(q^\top A)_+].
\end{equation}
The final equality follows by selecting items for which $q^\top A(X)$ is positive. Each direction $q$ specifies a linear trade-off between the components of the reward-resource vector, and $S_A(q)$ gives the maximum aggregate value attainable under that trade-off. In fractional knapsack, for instance, taking $q=(1,-\lambda)$ compares an item's expected reward with its expected resource consumption at a shadow price $\lambda$. Changes in available capacity can alter the relevant shadow price, but the support function records the attainable value across all such comparisons.

Since $\mathcal Z(A)$ is compact and convex, it is completely characterized by its support function. Consequently, the ordering of attainable allocation sets is equivalent to comparing their support functions across all reward-resource trade-offs.

\begin{proposition}[Operational comparison of predictive primitives]
\label{prop:operational_support}
Let $A_1,A_2\in L^1(\mu;\R_+^d)$ be $X$-measurable. Then
\begin{equation}
\label{eq:operational_support_order}
\mathcal Z(A_2)\subseteq\mathcal Z(A_1)
\quad\Longleftrightarrow\quad
S_{A_2}(q)\le S_{A_1}(q)\quad\text{for every }q\in\R^d.
\end{equation}
\end{proposition}

Proposition~\ref{prop:operational_support} establishes that operational dominance can be evaluated through the allocation values associated with linear reward-resource comparisons. A primitive with a larger attainable set supports at least as much aggregate value under every such comparison, allowing the decision-maker to adapt its allocation to different operational conditions without losing opportunities available under the dominated primitive. This characterization also connects the value of a predictive model to the distinctions it preserves between individual items. The support function in~\eqref{eq:allocation_support} selects items according to the sign of $q^\top A$, so a model's ability to distinguish items with different reward-resource compositions determines which selections can be implemented as the trade-off $q$ changes. We next examine how these distinctions are affected when predictive information is reduced.

\subsection{Information Garbling and the Value of Prediction}
\label{sec:garbling}

Consider Example~\ref{ex:queue}, and suppose that one predictive model distinguishes two groups of patients with different expected benefits and lengths of stay, while another assigns the same predictions to both groups. Under the first model, the hospital can prioritize either group according to the relative value of their clinical benefits and resource requirements. Under the second, the hospital must allocate to the two groups at the same rate because their predictions are identical. The additional distinction provided by the first model therefore expands the allocation policies available to the hospital, although the value of this flexibility depends on the capacity constraint and the resulting trade-off between patient benefits and bed utilization.

This relationship can be formalized through the theory of \emph{information garbling} \citep{Blackwell1953}. A garbling transforms a more informative representation into a less informative one by combining observations that were previously distinguishable. In the context of prediction, this occurs naturally when a model retains only a restricted representation $T=\psi(X)$ of the observed characteristics. The conditional mean vector associated with this representation satisfies
\begin{equation}
\label{eq:representation_cond_mean}
A_T=\expec[A\mid T],
\qquad A=\expec[Y\mid X].
\end{equation}
The prediction $A_T$ therefore averages the expected rewards and resource requirements of items that the representation cannot distinguish, potentially eliminating distinctions that would have supported different allocation decisions.

This relationship extends to probabilistic transformations of predictive information. Since allocation decisions depend jointly on expected rewards and resource requirements, we consider transformations that average all coordinates through a common kernel.

\begin{definition}[Simultaneous garbling]
\label{defn:garbling}
Let $A_1,A_2\in L^1(\mu;\R_+^d)$, and write $\nu_i=A_i\mu$ for their associated vector measures. We say that $A_2$ is a \emph{garbling} of $A_1$ if there exists a Markov kernel $K:\Omega\times\mcf\to[0,1]$ such that, for every $E\in\mcf$,
\begin{equation}
\label{eq:garbling_kernel}
\nu_2(E)=\int_\Omega K(\omega,E)\,A_1(\omega)\,\mu(\d\omega).
\end{equation}
The same kernel must satisfy this identity for every coordinate of the reward-resource vector.
\end{definition}

The common kernel ensures that reward and resource information is transformed jointly, encompassing conditional-mean coarsening in~\eqref{eq:representation_cond_mean} and comparisons between predictors constructed from different representations. Importantly, any allocation policy under the garbled primitive can be reproduced using the original information by averaging the policy through the same kernel. This preserves aggregate rewards and resource consumption, yielding the following result.

\begin{proposition}[Garbling and allocation value]
\label{prop:garbl_dec_val}
Let $A_1,A_2\in L^1(\mu;\R_+^d)$ be $X$-measurable. If $A_2$ is a garbling of $A_1$, then
\begin{equation}
\label{eq:zonoid_inclusion}
\mathcal Z(A_2)\subseteq\mathcal Z(A_1),
\end{equation}
and consequently $V_{f,B}(A_2)\le V_{f,B}(A_1)$ for every GAP $(f,B)$. Moreover, when $d=2$ and $A_1,A_2$ have the same nonzero mean, the converse holds:
\[
\mathcal Z(A_2)\subseteq\mathcal Z(A_1)
\quad\Longleftrightarrow\quad
A_2\text{ is a garbling of }A_1.
\]
\end{proposition}

The proof is provided in Appendix~\ref{appdx:proof_garb_dec_value}. Proposition~\ref{prop:garbl_dec_val} establishes that losing predictive information through garbling can only reduce allocation opportunities, independently of the downstream objective and resource constraints. For the common setting of one reward and one resource, this relationship is exact: two predictors with identical means can be ordered by garbling precisely when their attainable allocation sets are nested. This suggests that preserving information under garbling may provide a principled basis for training predictive models that support a broad class of allocation problems, without tailoring the prediction objective to any particular optimization problem.

\subsection{Measuring the Information Lost Through Garbling}
\label{sec:dec_geom}

To develop such a prediction objective, we first seek to quantify the information lost when a model combines items with different expected rewards and resource requirements. By Lemma~\ref{lem:threshold}, the allocation of an item under a comparison $q$ depends on the sign of $q^\top A$, which is unchanged when $A$ is multiplied by a positive constant. The allocation decision therefore depends on the composition of the item's reward-resource vector, while its magnitude determines its contribution to aggregate outcomes. This motivates representing predictive information through the distribution of reward-resource compositions, weighted by their magnitudes. Fix $w\in\R^d_{++}$ with $\expec[w^\top A]=1$ and write
\[
A=(w^\top A)Q,\qquad Q:=\frac{A}{w^\top A},
\]
so that $Q$ lies in the simplex $\Sigma_w:=\{u\in\R_+^d:w^\top u=1\}$ and $w^\top A$ measures the item's scale.

\begin{definition}[Slope measure]
\label{def:slope_measure}
Let $A\in L^1(\mu;\R_+^d)$ and $w\in\R^d_{++}$ satisfy $\expec[w^\top A]=1$. Define the probability measure $\beta_A$ by
\begin{equation}
\label{eq:tilted_measure}
\d\beta_A=(w^\top A)\,\d\mu.
\end{equation}
On $\{w^\top A>0\}$, let $Q=A/(w^\top A)$, with an arbitrary measurable value on the complement. The \emph{slope measure} of $A$ is the distribution $\tau_A:=Q_{\#}\beta_A$.
\end{definition}

The slope measure captures the allocation information contained in a predictive primitive. Substituting $A=(w^\top A)Q$ into~\eqref{eq:allocation_support} gives
\begin{equation}
\label{eq:support_slope_representation}
S_A(q)=\int_{\Sigma_w}(q^\top u)_+\,\tau_A(\d u),
\end{equation}
so that $\tau_A$ determines the attainable allocation set $\mathcal Z(A)$ by Proposition~\ref{prop:operational_support}.

We next characterize how garbling changes the slope measure. The following theorem shows that garbling is equivalent to a mean-preserving contraction of the distribution of normalized reward-resource compositions, providing a way to measure the information lost through garbling.

\begin{theorem}[Garbling and martingale slope measures]
\label{thm:garble_iff_mg}
Let $(\Omega,\mcf,\mu)$ be a standard Borel probability space and let $A_1,A_2\in L^1(\mu;\R_+^d)$ have the same nonzero mean. Choose a common $w\in\R^d_{++}$ with $\expec[w^\top A_i]=1$, and let $\tau_i$ be their slope measures. Then $A_2$ is a garbling of $A_1$ if and only if there exists a coupling $\Gamma\in\Pi(\tau_2,\tau_1)$ such that, for $(U_2,U_1)\sim\Gamma$,
\begin{equation}
\label{eq:martingale_slope_condition}
\expec_\Gamma[U_1\mid U_2]=U_2.
\end{equation}
\end{theorem}

The proof is provided in Appendix~\ref{apdx:proof_thm1}. Theorem~\ref{thm:garble_iff_mg} characterizes garbling as a mean-preserving contraction of the slope measure: each normalized reward-resource composition under the garbled primitive is an average of compositions under the original primitive. Consequently, for any convex function $\phi$ on $\Sigma_w$, Jensen's inequality gives
\[
\int_{\Sigma_w}\phi(u)\,\tau_{A_2}(\d u)
\le
\int_{\Sigma_w}\phi(u)\,\tau_{A_1}(\d u).
\]
The difference between these expectations quantifies the information lost through garbling, with the choice of $\phi$ determining the value assigned to different distinctions between reward-resource compositions.

Attainable-set containment admits a related characterization. Proposition~\ref{prop:directional_convex_order} in Appendix~\ref{apdx:directional_cx} establishes that $\mathcal Z(A_2)\subseteq\mathcal Z(A_1)$ if and only if the above inequality holds for every convex function of the form $\phi(u)=g(q^\top u)$, where $q\in\R^d$ and $g$ is convex. When $d=2$, the simplex $\Sigma_w$ is a line segment, so this requirement is equivalent to the inequality holding for every convex $\phi$. This establishes the converse in Proposition~\ref{prop:garbl_dec_val}.

For predictive models, we can construct the martingale coupling explicitly. Consider a model retaining the information in $\mathcal G\subseteq\sigma(X)$, with conditional mean predictions $\hat A=\expec[A\mid\mathcal G]$. The following lemma characterizes how averaging conditional expected outcomes affects their normalized compositions.

\begin{lemma}[Canonical coupling]
\label{lemma:can_couple}
Let $A\in L^1(\mu;\R_+^d)$, let $\mathcal G\subseteq\sigma(X)$ be a sub-$\sigma$-field, and define $\hat A=\expec[A\mid\mathcal G]$. Choose $w\in\R^d_{++}$ with $\expec[w^\top A]=1$, and assume $w^\top A>0$ and $w^\top\hat A>0$ almost surely. Let $Q=A/(w^\top A)$ and $\hat Q=\hat A/(w^\top\hat A)$. Then
\begin{equation}
\label{eq:canonical_coupling}
\Gamma_{\mathrm{can}}:=(\hat Q,Q)_{\#}\beta_A
\end{equation}
is a martingale coupling with marginals $(\tau_{\hat A},\tau_A)$. In particular,
\begin{equation}
\label{eq:canonical_cond_expectation}
\expec_{\beta_A}[Q\mid\mathcal G]=\hat Q.
\end{equation}
\end{lemma}

The proof is provided in Appendix~\ref{apdx:proof_of_can_couple}. Lemma~\ref{lemma:can_couple} allows us to quantify the information lost by a predictive model directly through the differences between the original and predicted reward-resource compositions. We use this relationship in Section~\ref{sec:prediction_losses} to construct prediction losses that can be evaluated using observed outcomes.

\section{From Predictive Information to Prediction Losses}
\label{sec:prediction_losses}

\subsection{Prediction Losses from Information Ordering}
\label{subsec:loss_family}

The preceding results show that garbling averages normalized reward-resource compositions, reducing the distinctions available for allocation. We now use this relationship to construct prediction losses that quantify the information lost by a predictive model and can be evaluated using observed outcomes.

Let $\mathcal G\subseteq\sigma(X)$ describe the information retained by a predictive model, with conditional mean prediction $\hat A=\expec[A\mid\mathcal G]$. Fix $w\in\R^d_{++}$ with $\expec[w^\top A]=1$, assume that $w^\top A$ and $w^\top\hat A$ are positive almost surely, and let $Q=A/(w^\top A)$ and $\hat Q=\hat A/(w^\top\hat A)$. By Lemma~\ref{lemma:can_couple}, $\tau_{\hat A}$ is a mean-preserving contraction of $\tau_A$. Consequently, for any convex function $\phi$ that extends differentiably to a neighborhood of $\Sigma_w$, we can measure the information lost through prediction by
\begin{equation}
\label{eq:mg_discrepancy}
\Delta_\phi(A,\hat A)
:=\int_{\Sigma_w}\phi(u)\,\tau_A(\d u)
-\int_{\Sigma_w}\phi(u)\,\tau_{\hat A}(\d u)
\ge 0.
\end{equation}
The choice of $\phi$ determines which differences in reward-resource compositions receive greater weight, yielding a family of measures of predictive information loss.

To use these measures for model training, we need to express them as losses between observed outcomes and predictions. For a differentiable convex function $\phi$, define its perspective $\Phi_\phi(a):=(w^\top a)\phi(a/(w^\top a))$, with $\Phi_\phi(0)=0$, and let $D_{\Phi_\phi}$ denote the corresponding Bregman divergence. The martingale relationship in Lemma~\ref{lemma:can_couple} implies
\begin{equation}
\label{eq:canonical_bregman_loss}
\Delta_\phi(A,\hat A)
=\expec[D_{\Phi_\phi}(A,\hat A)].
\end{equation}
Thus, the information lost through prediction can be measured by a divergence between the underlying conditional means and the model's predictions, with the normalization accounting for their relative reward-resource compositions.

The conditional mean $A=\expec[Y\mid X]$, however, is unobserved during training. The learner instead observes outcomes $Y$, so a useful prediction loss must preserve this information ordering when evaluated against $Y$. The following lemma establishes that Bregman divergences satisfy this property.

\begin{lemma}[Bregman decomposition]
\label{lem:bregman_split}
Let $A=\expec[Y\mid X]$, and let $\tilde A$ be an $X$-measurable predictor taking values where a differentiable convex potential $\Phi$ is well defined. If the expectations below are finite, then
\begin{equation}
\label{eq:bregman_split}
\expec[D_\Phi(Y,\tilde A)]
=\underbrace{\expec[D_\Phi(Y,A)]}_{\text{irreducible risk}}
+\underbrace{\expec[D_\Phi(A,\tilde A)]}_{\text{excess risk}}.
\end{equation}
\end{lemma}

For $\tilde A=\hat A$ and $\Phi=\Phi_\phi$, the excess risk in~\eqref{eq:bregman_split} equals the information loss $\Delta_\phi(A,\hat A)$. Each convex function $\phi$ therefore defines a supervised prediction loss whose excess risk measures the information lost through garbling. Since the irreducible risk is independent of the predictor, minimizing the expected loss against observed outcomes also minimizes this information loss.

\subsection{Normalized Mean Squared Error and Its Allocation Interpretation}
\label{subsec:normalized_mse}

The preceding results provide a family of prediction losses that measure the information lost through garbling. We now consider the quadratic potential $\phi(u)=\|u\|_2^2$, which yields a particularly useful objective for resource allocation. The resulting loss, which we call \emph{Normalized Mean Squared Error} (\nmse), is
\begin{equation}
\label{eq:nmse_loss_fn}
\ell_{\mathrm{NMSE}}(y,\tilde a)
:=(w^\top y)\left\|
\frac{y}{w^\top y}-\frac{\tilde a}{w^\top\tilde a}
\right\|_2^2,
\end{equation}
defined to be zero when $y=0$. \nmse measures the difference between the compositions of observed and predicted outcomes, weighted by each item's contribution to aggregate outcomes. For example, in hospital admissions, it evaluates how accurately a model captures the relative composition of expected clinical benefit and length of stay, with greater weight placed on patients who contribute more to aggregate outcomes. Since the loss depends only on observed outcomes and predictions, it can be minimized using standard supervised learning methods without solving an allocation problem during training.

Furthermore, \nmse can be incorporated into regression trees with the same computational complexity as conventional MSE. Specifically, consider a leaf $I$ with aggregate outcome vector $S_I=\sum_{i\in I}y_i$. Minimizing the empirical \nmse loss within the leaf yields
\begin{equation}
\min_{\tilde a}\sum_{i\in I}\ell_{\mathrm{NMSE}}(y_i,\tilde a)
=\sum_{i\in I}\frac{\|y_i\|_2^2}{w^\top y_i}
-\frac{\|S_I\|_2^2}{w^\top S_I},
\end{equation}
where terms with zero outcome vectors are defined to be zero. Since the first term is independent of the partition, candidate splits can be evaluated using only the aggregate outcome vectors of the resulting leaves, as with conventional MSE.

Importantly, \nmse has a direct interpretation in terms of allocation value. Recall that $S_A(q)$ represents the maximum aggregate outcome attainable under a linear comparison $q$. When a predictive model replaces $A$ with $\hat A=\expec[A\mid\mathcal G]$, the difference $S_A(q)-S_{\hat A}(q)$ measures the allocation value lost under that comparison. The following proposition establishes that excess \nmse risk aggregates these losses across different reward-resource trade-offs. Moreover, it shows that \nmse ranks calibrated predictors consistently with operational dominance.

\begin{proposition}[NormalizedMSE as integrated allocation-value loss]
\label{prop:nmse_integrated_support}
Let $A,\hat A\in L^1(\mu;\R_+^d)$ satisfy $\hat A=\expec[A\mid\mathcal G]$ and the assumptions of Lemma~\ref{lemma:can_couple}. Define $
L:=\expec[D_\Phi(A,\hat A)]
=\expec_{\beta_A}\bigl[\|Q-\hat Q\|_2^2\bigr]$.
Then
\begin{equation}
\label{eq:nmse_integrated_support}
L=2\sum_{j=1}^d\int_0^{1/w_j}
\left\{S_A(e_j-tw)-S_{\hat A}(e_j-tw)\right\}\,\d t,
\end{equation}
where $e_j$ denotes the $j$th coordinate vector in $\R^d$. Moreover, let $A_1,A_2$ be calibrated predictors for the same outcome $Y$, with $\expec[Y\mid A_i]=A_i$ and common nonzero mean. If $\mathcal Z(A_2)\subseteq\mathcal Z(A_1)$, then
\begin{equation}
\label{eq:nmse_operational_monotonicity}
\expec[\ell_{\mathrm{NMSE}}(Y,A_1)]
\le
\expec[\ell_{\mathrm{NMSE}}(Y,A_2)].
\end{equation}
\end{proposition}

The proof is provided in Appendix~\ref{appdx:proof_nmse_integrated_support}. Proposition~\ref{prop:nmse_integrated_support} establishes that excess \nmse risk measures the allocation value lost through prediction, integrated across a fixed collection of reward-resource trade-offs. Moreover, among calibrated predictors, a model supporting a larger attainable allocation set has weakly lower expected \nmse loss. These results establish a direct connection between predictive accuracy and allocation opportunities, allowing \nmse to be used as a supervised learning objective without tailoring model training to any particular downstream optimization problem. The normalization further ensures that the loss is invariant to positive rescaling of predictions, consistent with the threshold structure of optimal allocation policies.

While Proposition~\ref{prop:nmse_integrated_support} establishes that \nmse captures allocation value across different trade-offs, it remains to determine how prediction accuracy translates into performance for a specific allocation problem.

\subsection{Guarantees for Downstream Allocation Performance}
\label{sec:margin}

We now establish that the regret of using a predictive model in a downstream GAP can be bounded by its excess \nmse risk. In particular, a calibrated model with small excess risk achieves allocation value close to the full-information optimum, up to a problem-dependent constant, for any objective and resource constraints satisfying the regularity conditions of Theorem~\ref{thm:gap_regret}. Moreover, the guarantee improves when few items lie near the thresholds that determine optimal allocation decisions.

To characterize this improvement, recall from Lemma~\ref{lem:threshold} that optimal policies select items according to the sign of $q^\top A$ for comparisons $q$ in the dual cone $P^\star$ of~\eqref{eq:dual_cone}. Prediction errors affect allocation value when they change which side of a threshold an item falls on. When few items lie near these thresholds, such changes become less likely, allowing the regret to decrease faster with prediction error. We formalize this property through the following condition.

\begin{definition}[Slope margin condition]
\label{def:margin}
Let $\alpha\ge0$ and $C>0$. The primitive $A$ satisfies the \emph{slope margin condition} $\mathrm M_\alpha(C)$ if, for every $s>0$,
\begin{equation}
\label{eq:slope_margin_condition}
\sup_{\substack{q\in P^\star\\\|q\|_2=1}}
\tau_A\bigl(\{u\in\Sigma_w:|q^\top u|\le s\}\bigr)
\le Cs^\alpha.
\end{equation}
\end{definition}

The margin condition limits the share of items whose reward-resource compositions lie close to a decision threshold, with each item weighted by its contribution $w^\top A$ to aggregate outcomes. Larger values of $\alpha$ correspond to less of this weight near the thresholds, making allocation decisions less sensitive to prediction errors. The following theorem establishes how this property affects downstream regret.

\begin{theorem}[GAP regret rates]
\label{thm:gap_regret}
Suppose that $\hat A=\expec[A\mid\mathcal G]$ satisfies the conditions of Lemma~\ref{lemma:can_couple}. Consider a GAP $(f,B)$ for which $f$ is locally Lipschitz and $B$ is closed and convex. Assume there exists $z_0=(r_0,c_0)\in\mathcal Z(\hat A)$ with $c_0\in\operatorname{int}B$, and let $\eta>0$ satisfy $\mathbb B_{d_c}(c_0,\eta)\subseteq B$. Define
\[
\mathcal R_A:=\{Z_r(h):h\in\mch\},\qquad
R:=\sup_{h\in\mch}\|Z_r(h)-r_0\|_2,
\]
and let $M_f<\infty$ be a Lipschitz constant of $f$ on $\mathcal R_A+\mathbb B_{d_r}(0,\eta)$. With $L=\expec[D_\Phi(A,\hat A)]$ for the quadratic potential $\phi(u)=\|u\|_2^2$,
\begin{equation}
\label{eq:gap_value_bound}
0\le V_{f,B}(A)-V_{f,B}(\hat A)
\le C_{\mathrm{GAP}}\sqrt L,
\qquad
C_{\mathrm{GAP}}:=M_f\sqrt{1+(R/\eta)^2}.
\end{equation}
If $A$ additionally satisfies $\mathrm M_\alpha(C)$ with $\alpha>0$, then
\begin{equation}
\label{eq:margin_fast}
V_{f,B}(A)-V_{f,B}(\hat A)
\le C_{\mathrm{GAP}}\,\kappa_\alpha(C)
L^{\frac{1+\alpha}{2+\alpha}},
\end{equation}
where $
\kappa_\alpha(C):=(1+2/\alpha)(\alpha/2)^{2/(2+\alpha)}C^{1/(2+\alpha)}$.
\end{theorem}

When $d_c=0$, as in Example~\ref{ex:queue}, the GAP has no resource constraint, so the requirement $\mathbb B_{d_c}(c_0,\eta)\subseteq B$ is vacuous; $z_0$ can then be any element of $\mathcal Z(\hat A)$ and $\eta>0$ any radius, and the bounds hold as stated.

Theorem~\ref{thm:gap_regret} establishes that downstream regret decreases at least at the rate $\sqrt L$, and faster under the margin condition, at the rate $L^{(1+\alpha)/(2+\alpha)}$. In the two running examples, where $d=2$, the margin condition can hold with $\alpha$ up to 1, which improves the rate to $L^{2/3}$ (Appendix~\ref{appdx:proof_gap_regret}). These guarantees connect predictive accuracy directly to allocation performance: reducing excess \nmse risk improves the bound on the value lost in any GAP satisfying the theorem's conditions, without requiring a separate prediction objective for each allocation problem.

The bound also distinguishes the contribution of prediction quality from the sensitivity of the downstream allocation problem. The excess risk $L$ depends on the predictor, while $C_{\mathrm{GAP}}$ captures the sensitivity of the objective and the available feasibility slack. For example, in fractional knapsack a smaller budget leaves less room around feasible allocations, reducing $\eta$ and increasing $C_{\mathrm{GAP}}$, so the same prediction error can lead to greater regret. The proof, provided in Appendix~\ref{appdx:proof_gap_regret}, establishes these bounds without requiring the objective $f$ to be concave.

Importantly, the guarantee also applies to the allocation policy implemented using the predictions. For an optimal $\mathcal G$-measurable policy $\hat h$ based on $\hat A$, the conditional-mean relationship ensures that its expected rewards and resource consumption are preserved under the true primitive $A$. Consequently, $V_{f,B}(A;\hat h)=V_{f,B}(\hat A)$, and Theorem~\ref{thm:gap_regret} bounds the regret of the implemented policy relative to the full-information optimum. Because \nmse is invariant to positive rescaling of predictions, it determines each item's predicted composition, and a calibration step recovers the levels that this relationship requires. For a fitted model with output $T$, the calibrated prediction $A_T:=\expec[Y\mid T]=\expec[A\mid T]$ has the form $\expec[A\mid\mathcal G]$ with $\mathcal G=\sigma(T)$, and the following corollary bounds its regret by the excess \nmse risk of $T$ itself.

\begin{corollary}[Guarantee for fitted predictors]
\label{cor:fitted_predictors}
Let $T$ be an $X$-measurable predictor satisfying the conditions of Lemma~\ref{lem:bregman_split}, with excess \nmse risk
\[
L_T:=\expec[\ell_{\mathrm{NMSE}}(Y,T)]-\expec[\ell_{\mathrm{NMSE}}(Y,A)],
\]
and suppose that $\hat A=A_T$ and the GAP $(f,B)$ satisfy the conditions of Theorem~\ref{thm:gap_regret}. Then the bounds~\eqref{eq:gap_value_bound} and~\eqref{eq:margin_fast} hold for $\hat A=A_T$ with $L$ replaced by $L_T$. Moreover, every $\sigma(T)$-measurable policy $\hat h$ attaining $V_{f,B}(A_T)$ is feasible under $A$ and satisfies $V_{f,B}(A;\hat h)=V_{f,B}(A_T)$, so these bounds also apply to its regret $V_{f,B}(A)-V_{f,B}(A;\hat h)$.
\end{corollary}

By Lemma~\ref{lem:bregman_split}, $L_T=\expec[D_\Phi(A,T)]$. Applying the lemma again, with $A$ in place of $Y$ and $T$ in place of $X$, gives
\[
L_T=\expec[D_\Phi(A,A_T)]+\expec[D_\Phi(A_T,T)]\ge\expec[D_\Phi(A,A_T)],
\]
and both bounds of Theorem~\ref{thm:gap_regret} increase with $L$. The statement for $\hat h$ follows because $\hat h$ depends on $X$ only through $T$, so $\expec[\hat h(X)A]=\expec[\hat h(X)A_T]$. The corollary therefore holds even when $T$ is not calibrated. Since \nmse depends on $T$ only through $T/(w^\top T)$, it also holds when $A_T$ conditions only on this normalized prediction, so the calibration needs to recover only the conditional mean outcomes given the predicted composition. In our computational experiments, we use isotonic regression on held-out or out-of-bag observations to calibrate the predicted reward-resource compositions and, where required by the allocation problem, the predicted resource requirements.

\section{Computational Experiments}
\label{sec:experiment_design}

We evaluate \nmse on synthetic allocation problems and a retrospective ICU application using MIMIC-IV data. We compare its downstream allocation performance with conventional prediction losses and decision-focused learning methods, using neural networks and regression trees as predictive architectures.
\subsection{Experimental Setup}
\label{subsec:experiment_design}

For each experiment, we train predictive models on observed features and reward-resource outcomes, and evaluate their allocation performance on held-out observations. Predictions are used to solve the corresponding allocation problem, and the resulting decisions are evaluated against observed outcomes. We compare their performance with an oracle that solves the same problem using realized outcomes, measuring percentage regret as
\begin{equation}
\label{eq:experiment_percent_regret}
\mathrm{PctRegret}
=100\,\frac{V_{\mathrm{oracle}}-V_{\mathrm{method}}}{V_{\mathrm{oracle}}},
\end{equation}
where $V_{\mathrm{oracle}}>0$ and $V_{\mathrm{method}}$ denote the oracle and achieved objective values, respectively. We report average regret across matched repetitions or evaluation folds, together with its standard error. In capacity-constrained problems, items are ranked using their predicted reward-resource ratios, and the capacity is then filled using their true resource requirements, which ensures feasibility.

We compare \nmse with conventional MSE and applicable decision-focused learning methods, including SPO+ \citep{elmachtoub2022smart}, QPTL \citep{wilder2019QPTL}, LODL \citep{shah2022_lodl}, Dual-Guided Loss (DGL) \citep{paulson2025dual}, and DAML \citep{chung2026_daml}. Comparisons use common data splits and predictive architectures wherever applicable.

The normalization vector $w\in\R_{++}^d$ determines which reward-resource compositions receive greater emphasis during training. Proposition~\ref{prop:nmse_integrated_support} shows that \nmse aggregates allocation-value losses over comparisons of the form $e_j-tw$, so the relative weights in $w$ influence the trade-offs emphasized by the prediction objective. When training a model for use across different allocation problems, we select $w$ based on the observed scales of the outcome components and retain a common normalization. When the intended allocation problem is known, $w$ can instead be selected to emphasize comparisons relevant to that problem, following the procedure in Appendix~\ref{appdx:sensitivity_analysis}. Section~\ref{subsec:selecting_w} compares these choices.

\subsection{Synthetic Allocation Experiments}
\label{subsec:synthetic_experiments}

We evaluate \nmse across six allocation settings. We first consider Lagrangian selection and fractional knapsack when both rewards and resource requirements are uncertain, using two data-generating processes termed \emph{partial-use} and \emph{covariate-ratio}. In the covariate-ratio model, different observed features determine the magnitude and relative composition of the conditional expected outcomes. In the partial-use model, items occasionally use only a fraction of their typical resource requirement while part of their reward does not depend on use, such that the conditional expectation of the reward-resource ratio differs from the ratio of conditional expectations. Outcome magnitudes in this model are also heavy-tailed and only partly predictable from the features. To benchmark \nmse against decision-focused learning methods developed for fractional knapsack with known resource requirements, we additionally consider two such settings using the \emph{sinusoidal} and \emph{polynomial} models of \citet{investigate_fractional} and \citet{elmachtoub2022smart}, respectively.

In each setting, we generate 2,048 training observations and 512 evaluation observations and replicate the experiment 100 times. We compare \nmse with uniform and selected normalizations against conventional MSE, RatioMSE \citep{investigate_fractional}, and the applicable decision-focused learning methods, using the same neural network architecture and matched training conditions across methods. We use 80\% of the training data to train each model and the remaining 20\% to select the training epoch and to calibrate the predicted reward-resource ratios via isotonic regression (Appendix~\ref{appdx:synthetic_training}). Appendix~\ref{appdx:synthetic_experiments} provides the complete experimental specifications.

\providecommand{\bestregret}[1]{\textbf{#1}}
\providecommand{\bestregret}[1]{\textbf{#1}}
\begin{table}[ht]
  \centering
  \caption{Synthetic allocation experiments: test percent regret,
    mean (standard error) over 100 repetitions. Each method is
    trained on 80\% of the training observations, with the
    training epoch selected and predictions calibrated on the
    remaining 20\%. Bold: lowest mean in each column.}
  \label{tab:results_knapsack_grid}
  \small
  \setlength{\tabcolsep}{3.5pt}
  \begin{tabular}{@{}lcccccc@{}}
    \toprule
    & \multicolumn{2}{c}{Lagrangian} & \multicolumn{2}{c}{Knapsack, predicted $C$} & \multicolumn{2}{c}{Knapsack, known $C$} \\
    \cmidrule(lr){2-3}\cmidrule(lr){4-5}\cmidrule(lr){6-7}
    Method & Part. & Cov. & Part. & Cov. & Sin. & Poly. \\
    \midrule
    \nmse$(\tfrac12,\tfrac12)$ & 14.7 (1.0) & 6.2 (0.4) & \bestregret{1.8} (0.1) & \bestregret{4.3} (0.3) & 16.7 (0.2) & \bestregret{3.3} (0.3) \\
    \nmse (selected $w$) & \bestregret{14.4} (0.9) & 6.1 (0.4) & \bestregret{1.8} (0.1) & \bestregret{4.3} (0.3) & \bestregret{16.2} (0.2) & \bestregret{3.3} (0.3) \\
    RatioMSE & 16.5 (1.0) & 9.3 (0.6) & \bestregret{1.8} (0.1) & 6.4 (0.4) & \bestregret{16.2} (0.2) & 3.8 (0.3) \\
    MSE & 44.9 (3.0) & 13.0 (0.7) & 5.3 (0.5) & 8.5 (0.4) & 16.4 (0.2) & 3.7 (0.3) \\
    SPO+ & 16.6 (1.2) & \bestregret{5.7} (0.3) & -- & -- & 17.2 (0.2) & 3.4 (0.3) \\
    QPTL & 101.4 (4.4) & 49.4 (4.2) & -- & -- & 25.5 (0.7) & 3.7 (0.4) \\
    DGL & 16.4 (1.1) & 6.6 (0.4) & -- & -- & 22.6 (0.4) & 3.5 (0.4) \\
    DAML & 65.1 (5.7) & 13.5 (0.9) & 7.3 (0.5) & 8.1 (0.5) & 17.0 (0.2) & 3.5 (0.3) \\
    LODL & 25.1 (1.5) & 9.0 (0.5) & 3.9 (0.3) & 6.9 (0.4) & 16.8 (0.2) & 3.4 (0.3) \\
    \bottomrule
  \end{tabular}
\end{table}

Table~\ref{tab:results_knapsack_grid} shows that \nmse substantially outperforms conventional MSE when both rewards and resource requirements are uncertain, reducing allocation regret by approximately 49\% to 67\% across the four settings even with uniform normalization. The improvements are particularly pronounced under the partial-use model, where \nmse reduces regret from 44.9\% to 14.7\% in Lagrangian selection and from 5.3\% to 1.8\% in fractional knapsack. In comparison, standardizing the outcomes in MSE does not reduce regret in Lagrangian selection (46.1\%), and tuning their relative weights reduces it only to 38.5\% (Appendix~\ref{appdx:synthetic_mechanism}). These results highlight the importance of preserving the relative composition of conditional expected outcomes for allocation decisions.

Furthermore, \nmse achieves lower regret than every decision-focused learning method in five of the six settings. In the remaining setting, Lagrangian selection under the covariate-ratio model, SPO+ attains a regret of 5.7\% compared with 6.1\% for \nmse with selected normalization. \nmse is also applicable to fractional knapsack with uncertain resource requirements, where SPO+, QPTL, and DGL cannot be used. Even in fractional knapsack with known resource requirements, for which these methods are specifically designed, \nmse achieves the lowest regret under the polynomial model and regret within 0.1 percentage points of the best-performing method under the sinusoidal model.

\begin{figure}[ht]
  \centering
  \includegraphics[width=\textwidth]{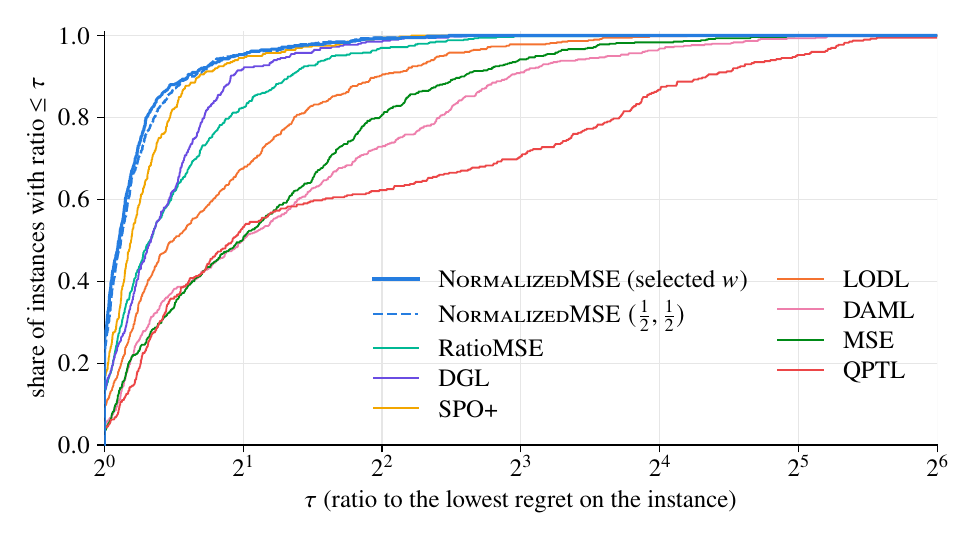}
  \caption{Performance profiles of the calibrated methods across the six synthetic allocation settings (100 repetitions per setting). Each curve reports the proportion of repetitions in which the regret of a method is within a factor $\tau$ of the lowest regret attained by the applicable methods. SPO+, QPTL, and DGL are evaluated in the four settings to which they apply. Performance ratios are computed relative to the methods included in the comparison \citep{dolan2002benchmarking}.}
  \label{fig:performance_profile}
\end{figure}

Across the six allocation settings, \nmse achieves the strongest overall performance. Figure~\ref{fig:performance_profile} compares the methods across individual repetitions using the performance profile of \citet{dolan2002benchmarking}. Both variants of \nmse achieve regret within a factor of 1.5 of the best applicable method in 89\% of repetitions and within a factor of 2 in 95\% of repetitions, outperforming all other methods at both thresholds. The corresponding proportions for the next best method, SPO+, are 87.5\% and 94.5\%, compared with 38\% and 50\% for conventional MSE. Remarkably, \nmse with uniform normalization achieves this performance using the same prediction loss across all six settings. These results demonstrate that preserving the relative composition of conditional expected outcomes can yield superior allocation performance overall to training predictive models specifically for each downstream allocation problem.

We further find that \nmse performs well even without calibrating the predicted reward-resource ratios. Under the partial-use model, calibration reduces the Lagrangian selection regret of MSE and RatioMSE by 17.7 and 3.1 percentage points, respectively, while the regret of \nmse with selected normalization changes by less than one percentage point. In fact, prior to calibration, \nmse with selected normalization achieves the lowest regret among all methods in both Lagrangian selection settings, at 13.8\% and 5.1\%, respectively (Table~\ref{tab:results_knapsack_grid_uncal}).

\paragraph{Selecting the normalization.}
\label{subsec:selecting_w}

We next examine the extent to which allocation performance can be further improved by selecting the normalization for a given allocation problem. Specifically, we consider fractional knapsack with uncertain resource requirements and vary capacity from 2\% to 75\% of total resource requirements, thereby varying the threshold at which items are selected. We compare eleven fixed normalizations of the form $w\propto(p,1-p)$ with the normalization selected using our proposed procedure in Appendix~\ref{appdx:sensitivity_analysis}. We conduct the experiments using random forests under the covariate-ratio model and neural networks under the partial-use model, generating 20,000 training observations and 10,000 evaluation observations over 100 independent repetitions.

We find that the optimal normalization can vary substantially with capacity. With random forests, the lowest regret at capacities of 10\% or less is attained by normalizations with $p\in[0,0.1]$, whereas capacities of 25\% or more favor normalizations with $p\in[0.65,0.8]$. Consequently, optimally selecting the normalization reduces regret relative to uniform normalization by 0.9 to 2.0 percentage points at the three tightest capacities. The performance of neural networks is considerably less sensitive to the choice of normalization, with regret varying by less than 0.2 percentage points across all fixed normalizations at every capacity.

\begin{table}[htbp!]
  \centering
  \caption{Excess test percent regret of the selected normalization over the best fixed normalization in hindsight, mean (standard error) over 100 repetitions.\\
  Random forests: covariate-ratio model; neural network: partial-use model.
  Negative means the selected normalization was better.}
  \label{tab:select_w}
  \small
  \begin{tabular}{@{}lcc@{}}
    \toprule
    Capacity & Random forest & Neural network \\
    \midrule
    2\%  & $+$0.35 (0.41) & $+$0.14 (0.12) \\
    5\%  & $+$0.31 (0.22) & $+$0.11 (0.05) \\
    10\% & $+$0.01 (0.14) & $+$0.05 (0.03) \\
    25\% & $+$0.06 (0.05) & 0.00 (0.01) \\
    50\% & $+$0.10 (0.03) & 0.00 (0.01) \\
    75\% & $+$0.17 (0.01) & 0.00 (0.00) \\
    \bottomrule
  \end{tabular}
\end{table}

Table~\ref{tab:select_w} shows that our proposed selection procedure recovers nearly all the benefits of optimally selecting the normalization in hindsight. With random forests, the procedure captures 82\% to 99\% of the attainable improvement over uniform normalization at the three tightest capacities and achieves regret within 0.36 percentage points of the best fixed normalization at every capacity. Across both predictive architectures, the selected normalization achieves regret within 0.2 percentage points of the best fixed normalization at capacities of 10\% or more. Thus, even when the optimal normalization varies substantially across allocation problems, our procedure achieves near-optimal performance without having to train a separate predictive model for each candidate normalization. We further demonstrate in Appendix~\ref{appdx:select_w_experiments} that the performance of the procedure is robust to the choice of boundary kernel.

\subsection{ICU Resource Allocation Using Real-World Data}
\label{subsec:icu_mg11_experiments}

We next evaluate \nmse in the ICU admission setting of Example~\ref{ex:queue}, using patient records from MIMIC-IV \citep{PhysioNet-mimiciv-3.1}. In this setting, admitting additional patients generates clinical value while increasing congestion for the entire ICU. We use the percentile rank of the Oxford Acute Severity of Illness Score (OASIS) as a proxy for the clinical value of admitting a patient and ICU length of stay as the corresponding resource requirement. We predict these outcomes using patient characteristics and clinical information recorded within the first two hours of ICU admission (Appendix~\ref{appdx:icu_cohort}). The resulting cohort contains 94,444 eligible ICU stays, which we evaluate using 100-fold cross-validation.

Each held-out fold of approximately 945 stays forms an allocation instance. For an admission policy $h\in[0,1]^n$, let $z_r(h)=n^{-1}\sum_i R_i h_i$ denote aggregate clinical value and $z_c(h)=\Lambda n^{-1}\sum_i C_i h_i$ the offered load under arrival rate $\Lambda$. Following~\eqref{eq:icu_example}, we solve
\begin{equation}
\label{eq:mgkk_experiment_objective}
\max_{h\in[0,1]^n}\quad z_r(h)\bigl[1-\operatorname{ErlB}\bigl(N,z_c(h)\bigr)\bigr],
\end{equation}
where $N$ denotes ICU bed capacity. To examine allocation performance under different levels of congestion, we consider nine operating regimes given by three ICU capacities ($N\in\{10,20,50\}$) and three arrival rates for each capacity, calibrated such that the oracle's policy deems approximately 1\%, 10\%, and 50\% of patients eligible for admission before blocking.

We compare \nmse with uniform and selected normalizations against conventional MSE and the applicable decision-focused learning methods, LODL and DAML. All methods use the same random forest architecture and evaluation folds, with predictions calibrated using out-of-bag observations. An important distinction between the methods is that MSE and uniform \nmse train a single predictive model for all nine operating regimes, whereas LODL, DAML, and \nmse with selected normalization train a separate model for each regime. To further examine the ability of these models to generalize across operating regimes, we evaluate each of their nine trained models in every regime, allowing us to compare uniform \nmse with the best models selected in hindsight. Appendix~\ref{appdx:icu_experiments} provides the complete experimental specifications.

\providecommand{\bestregret}[1]{\textbf{#1}}
\begin{table}[htbp!]
  \centering
  \caption{MIMIC-IV ICU admission under Example~\ref{ex:queue}: test percent regret after out-of-bag calibration, \\ mean (standard error) over 100 cross-validation folds. \\ Last three columns: for each setting, the method's model trained for the setting with the lowest regret in that setting, chosen in hindsight. \\ Bold: lowest mean among the first five columns.}
  \label{tab:results_mimic}
  \small
  \setlength{\tabcolsep}{2.5pt}
  \begin{tabular}{@{}cccccccccc@{}}
    \toprule
    & & \multicolumn{2}{c}{\nmse} & & & & \multicolumn{3}{c}{Best training setting in hindsight} \\
    \cmidrule(lr){3-4}\cmidrule(lr){8-10}
    $N$ & Admitted & selected $w$ & $(\tfrac12,\tfrac12)$ & MSE & DAML & LODL & DAML & LODL & selected $w$ \\
    \midrule
    10 & 1\% & \bestregret{82.7} (0.7) & 85.2 (0.6) & 85.7 (0.5) & 86.9 (0.5) & 84.2 (0.8) & 85.7 (0.5) & 82.6 (0.8) & 82.7 (0.7) \\
     & 10\% & \bestregret{69.1} (0.4) & 69.5 (0.5) & 70.2 (0.4) & 70.2 (0.4) & 72.8 (0.5) & 70.0 (0.4) & 69.4 (0.5) & 69.1 (0.5) \\
     & 50\% & \bestregret{42.0} (0.3) & 42.2 (0.3) & 43.1 (0.3) & 43.0 (0.3) & 44.3 (0.3) & 43.0 (0.3) & 44.1 (0.3) & 42.0 (0.3) \\
    \midrule
    20 & 1\% & \bestregret{82.7} (0.7) & 85.2 (0.6) & 86.4 (0.6) & 86.2 (0.6) & 84.7 (0.8) & 86.0 (0.5) & 83.0 (0.8) & 82.7 (0.7) \\
     & 10\% & \bestregret{69.6} (0.5) & 69.8 (0.5) & 70.7 (0.4) & 70.6 (0.4) & 72.4 (0.5) & 70.4 (0.5) & 69.6 (0.5) & 69.4 (0.5) \\
     & 50\% & \bestregret{43.2} (0.3) & 43.6 (0.3) & 44.2 (0.3) & 44.5 (0.3) & 45.5 (0.3) & 44.2 (0.3) & 45.3 (0.3) & 43.2 (0.3) \\
    \midrule
    50 & 1\% & \bestregret{82.9} (0.7) & 85.1 (0.7) & 86.5 (0.6) & 86.5 (0.5) & 84.6 (0.6) & 86.3 (0.5) & 83.9 (0.7) & 82.9 (0.7) \\
     & 10\% & \bestregret{69.9} (0.5) & \bestregret{69.9} (0.5) & 71.4 (0.4) & 71.3 (0.5) & 73.0 (0.5) & 70.8 (0.4) & 69.8 (0.5) & 69.5 (0.5) \\
     & 50\% & \bestregret{44.5} (0.4) & 44.6 (0.4) & 45.4 (0.3) & 45.6 (0.3) & 46.2 (0.4) & 45.3 (0.3) & 46.2 (0.4) & 44.3 (0.4) \\
    \bottomrule
  \end{tabular}
\end{table}

Table~\ref{tab:results_mimic} demonstrates that a single predictive model trained using uniform \nmse matches the best decision-focused model selected in hindsight. Across the nine operating regimes, uniform \nmse achieves an average regret of 66.1\%, compared with 67.1\% for conventional MSE and 66.0\% and 67.1\% for the best single models trained using LODL and DAML, respectively. Furthermore, uniform \nmse outperforms conventional MSE in every operating regime, reducing regret by 0.5 to 1.5 percentage points. These results demonstrate that training a predictive model to preserve the relative composition of conditional expected outcomes can improve allocation performance across operating regimes, even relative to models trained specifically to optimize downstream allocation objectives.

\begin{figure}[ht]
  \centering
  \includegraphics[width=\textwidth]{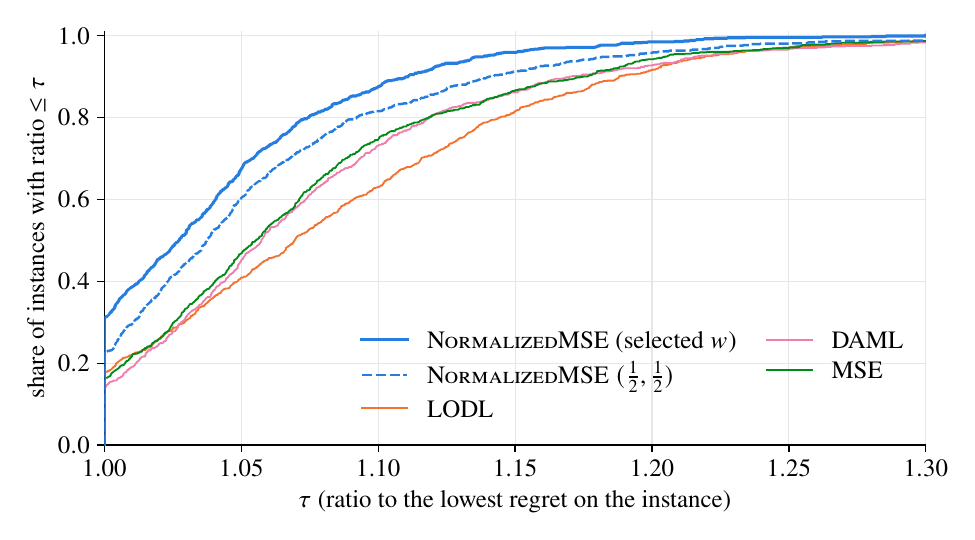}
  \caption{Performance profiles of the calibrated methods in the ICU admission study (100 cross-validation folds in each of nine operating regimes). Each curve reports the proportion of fold-regime combinations in which the regret of a method is within a factor $\tau$ of the lowest regret attained by the five methods. \nmse with selected normalization, DAML, and LODL are evaluated in the regime for which they are trained. Fewer than 2\% of the ratios of any method exceed 1.3.}
  \label{fig:performance_profile_icu}
\end{figure}

When the operating regime is known, selecting the normalization further improves allocation performance. \nmse with selected normalization achieves the lowest average regret in all nine regimes and reduces regret relative to conventional MSE by 0.9 to 3.7 percentage points. The benefits of selecting the normalization are particularly pronounced when congestion is high and only 1\% of patients are eligible for admission, reducing regret relative to uniform \nmse by 2.2 to 2.5 percentage points. In these regimes, the selected normalization places nearly all its weight on length of stay, consistent with our findings in the synthetic fractional knapsack experiments that tighter capacity constraints favor normalizations emphasizing resource consumption. Figure~\ref{fig:performance_profile_icu} compares the methods across the 900 combinations of folds and operating regimes. \nmse with selected normalization achieves regret within 5\% of the lowest regret in 67\% of these instances and within 10\% in 88\%, compared with 60\% and 82\% for uniform \nmse and at most 47\% and 75\% for the remaining methods.

Remarkably, these improvements persist even when we allow the decision-focused methods to select their training regime in hindsight for each evaluation regime, as reported in the last three columns of Table~\ref{tab:results_mimic}. \nmse with selected normalization achieves lower regret than DAML in all nine regimes, by 0.8 to 3.3 percentage points. The best LODL models in hindsight come within 0.1 percentage points of \nmse at best when 1\% or 10\% of patients are eligible for admission, and \nmse reduces regret by 1.7 to 2.1 percentage points when 50\% are eligible. Thus, even when decision-focused learning methods have the additional benefit of selecting their training objectives based on downstream performance, \nmse achieves superior allocation performance. We further find that the improvements from \nmse are robust to calibration, which changes the regret of every method by at most 1.6 percentage points (Appendix~\ref{appdx:icu_uncalibrated}).

\section{Conclusion}

In this paper, we study the value of predictive information in resource allocation and use this characterization to develop a new approach to training predictive models. We show that allocation regret arising from information loss can be characterized through changes in the relative composition of conditional expected outcomes. This characterization allows us to construct a family of prediction losses, \nmse, that directly capture the value of predictive information across allocation problems. Remarkably, minimizing these losses requires only a modification to the supervised learning objective, allowing us to leverage existing machine learning architectures while obtaining theoretical guarantees on downstream allocation performance.

Our computational results demonstrate that this approach substantially improves upon conventional MSE and achieves the best overall performance across a range of allocation problems, including those for which existing decision-focused learning methods are inapplicable. Furthermore, when the downstream allocation problem is known, we show how its structure can be exploited to improve allocation performance by selecting the normalization prior to model training. These findings are particularly valuable in operational environments such as ICUs, where predictive models must support allocation decisions under continuously changing resource constraints.

More broadly, our results suggest that characterizing the value of predictive information provides a promising avenue for developing prediction objectives for operations management problems. An interesting direction for future research is to extend this approach to dynamic resource allocation, where the value of preserving distinctions between items depends on how current allocation decisions affect future allocation opportunities.

\bibliographystyle{informs2014}
\bibliography{main}


\newpage

\begin{APPENDICES}

  \section{Proof of Lemma \ref{lem:threshold}}
\label{apdx:proof_threshold}

The proof follows a standard scalarization-and-threshold logic: first support a cone-maximal aggregate payoff by a dual direction, then solve the resulting scalar linear problem over $0\le h\le 1$. This is closely related to scalarization results in vector optimization (see \citealt{jahn2009vector}) and to the classical bathtub principle used in \cite{lieb2001analysis} for bounded measurable controls.
Lemma~\ref{lem:threshold} extends this structure to GAPs with nonlinear objectives, where it identifies the prediction geometry relevant for downstream allocation.

\subsection*{Step 1: Reduction to the feature space and removal of the constraint.}
Let $\mu_X := X_{\#}\mu$ be the pushforward of $\mu$ under $X$. 
Recall $A \equiv A(X) := \expec[Y\mid X]$, and write $A=(A_r,A_c)$.
By Lemma~\ref{lem:suff_cond_mean}, for every admissible policy $h:\R^p\to[0,1]$,
\[
\expec_\mu[h(X)Y] = \expec_\mu[h(X)A]
= \int_{\R^p} h(x)A(x)\,\mu_X(\d x).
\]
Thus, the GAP is equivalently
\[
\max_{h\in\mch}
f\left(\int h\,A_r\,\d\mu_X\right)
\quad
\text{s.t.}\quad
\int h \,A_c\,\d\mu_X\in B,
\]
where we identify $\mch$ with $\left\{ h\in L^\infty(\mu_X):0\le h\le1 \right\}$; policies agreeing $\mu_X$-a.e.\ induce the same aggregate. 
Define the extended-real-valued function
\[
\bar f(r,c)
:=
\begin{cases}
f(r), & c\in B,\\
-\infty, & c\notin B,
\end{cases}
\]
and recall the cone $P :=P_1\times(-P_2)\subseteq\R^{d}$ of Definition~\ref{defn:hpp}.
Then the original GAP is equivalent to
\[ \max_{h\in\mch} \bar f\left(\int_{\R^p}h \, A \, \d\mu_X \right).\]
Because $B$ is closed and $f$ is upper semicontinuous, $\bar f$ is upper semicontinuous.
Moreover, since $f$ is $P_1$-increasing and
$B$ is $P_2$-downward, $\bar f$ is $P$-increasing.

\subsection*{Step 2: Attainable payoffs form a convex and compact set.}
Equip $L^\infty(\mu_X)$ with the weak-star topology $\sigma(L^\infty,L^1)$. 
The set $\mch$ is weak-star closed and contained in the unit ball of $L^\infty(\mu_X)$.
Hence, by Banach--Alaoglu, $\mch$ is weak-star compact. 
Define $T:\mch\to\R^d$ as 
\[
T(h) := \int_{\R^p} h \, A\, \d\mu_X.
\]
Since each coordinate of $A$ belongs to $L^1(\mu_X)$, the coordinate maps
\[
h\longmapsto
\int_{\R^p} h\, A_j \, \d\mu_X
\]
are weak-star continuous. Hence $T$ is weak-star continuous, and its image $Z:=T(\mch)$ is compact. 
Since $\mch$ is convex and $T$ is linear, $Z$ is also convex. Thus $Z\subset\R^d$ is compact and convex.

Next, let $O$ be the set of all optimal aggregate vectors of the GAP. That is,
\begin{equation}
    O := \operatorname*{arg\,max}_{z\in Z}\bar f(z). 
\end{equation}
Since $\bar f$ is upper semicontinuous, $Z$ is compact, and the optimal value is finite, $O$ is nonempty and compact.

\subsection*{Step 3: A $P$-maximal optimal aggregate.}
Recall the dual cone $P^\star$ of~\eqref{eq:dual_cone}, and write $z\preceq z'$ if $z'-z\in P$.
Since $P$ is pointed, $\operatorname{int}P^\star$ is nonempty; fix $v_0\in\operatorname{int}P^\star$ and choose
\[
z_\star\in\operatorname*{arg\,max}_{z\in O}v_0^\top z,
\]
which exists because $O$ is nonempty and compact.
We claim that $z_\star$ is maximal in $Z$ with respect to $\preceq$.
Suppose, to the contrary, that there exists $z'\in Z$ with $z'-z_\star\in P\setminus\{0\}$.
Since $\bar f$ is $P$-increasing,
\[
\bar f(z')\ge\bar f(z_\star).
\]
Since $z_\star\in O$, equality must hold, so $z'\in O$.
Since $v_0\in\operatorname{int}P^\star$ and $z'-z_\star\in P\setminus\{0\}$, we have $v_0^\top(z'-z_\star)>0$, that is, $v_0^\top z_\star<v_0^\top z'$, which contradicts the choice of $z_\star$.
Hence $z_\star$ is maximal in $Z$ with respect to $\preceq$.

\subsection*{Step 4: Hyperplane separation and the scalar linear problem.}
Since $z_\star$ is $P$-maximal, $(Z-z_\star)\cap\operatorname{int}P=\varnothing$.
By the hyperplane separation theorem applied to the disjoint convex sets $Z-z_\star$ and $\operatorname{int}P$, there exists $v\in P^\star\setminus\{0\}$ such that $v^\top(z-z_\star)\le0\le v^\top p$ for all $z\in Z$ and $p\in\operatorname{int}P$.
Hence $z_\star$ maximizes $v^\top z$ over $Z$.
Let $h_\star\in\mch$ satisfy $T(h_\star)=z_\star$. Then
\[
\sup_{h\in\mch}\int h\,v^\top A\,\d\mu_X=\int h_\star\,v^\top A\,\d\mu_X,
\]
so $h_\star$ solves the scalar linear problem.
Let $m_\star:=v^\top A$.
Since $0\le h\le1$,
\[
\int h\,m_\star\,\d\mu_X\le\int(m_\star)_+\,\d\mu_X,
\]
with equality at $\1[m_\star>0]\in\mch$, which is measurable because $m_\star$ is.
Since $h_\star$ is optimal, it attains this bound, so
\[
h_\star=\1[m_\star>0]+g\,\1[m_\star=0]\quad\mu_X\text{-a.e.}
\]
for some measurable $g$ with $0\le g\le1$.
Because $T(h_\star)=z_\star\in O$, this threshold policy is optimal for the GAP.
Finally, $P^\star=P_1^\star\times(-P_2^\star)$, so $v=(t_\star,-\lambda_\star)$ with $t_\star\in P_1^\star$ and $\lambda_\star\in P_2^\star$, where $(t_\star,\lambda_\star)\ne(0,0)$ because $v\ne0$. Hence $m_\star=t_\star^\top A_r-\lambda_\star^\top A_c$.
\hfill\Halmos
\newpage

  \section{Proof of Proposition~\ref{prop:garbl_dec_val}}
\label{appdx:proof_garb_dec_value}
\proof{Proof.}
Let $K$ witness the garbling of $A_1$ into $A_2$.
Write $\mch_\Omega:=\{g:\Omega\to[0,1]\ \mcf\text{-measurable}\}$ for the controls defined directly on $\Omega$; unlike members of $\mch$, these need not be functions of $X$ alone.
For any $h\in\mch$, define
\[
    g(\omega):=\int_\Omega h(X(\omega'))\,K(\omega,\d\omega'),
\]
so that $g\in\mch_\Omega$, and project it back by setting $\tilde h(X)=\expec[g\mid X]$.
Note that $\tilde h \in \mch$ since $0\le g\le1$.
By the garbling identity and $X$-measurability of $A_1$,
\[
    \expec[h(X)A_2]
    =
    \expec[gA_1]
    =
    \expec[\tilde h(X)A_1].
\]
Hence $\mathcal Z(A_2)\subseteq\mathcal Z(A_1)$.
Every feasible aggregate under $A_2$ is therefore attainable
under $A_1$ with the same objective value, yielding
$V_{f,B}(A_2)\le V_{f,B}(A_1)$.
\hfill\Halmos
\endproof

\subsection{The two-dimensional case}

When the primitive is two-dimensional and its mean is fixed,
garbling is equivalent to value dominance across GAPs.
In fact, it suffices to compare ordinary fractional knapsack
problems across all resource budgets.

\begin{lemma}[Two-dimensional characterizations]
\label{lemma:zonoid_iff_garbling_binary}
Under the assumptions of
Theorem~\ref{thm:garble_iff_mg}, let
$A_i=(A_{i,r},A_{i,c})$ be $X$-measurable, with
$\expec[A_1]=\expec[A_2]\ne0$.
The following are equivalent:
\begin{enumerate}
    \item $A_2$ is a garbling of $A_1$.
    \item $\mathcal Z(A_2)\subseteq\mathcal Z(A_1)$.
    \item $V_{f,B}(A_2)\le V_{f,B}(A_1)$ for every GAP
    $(f,B)$
    \item $F_2(b)\le F_1(b)$ for every $b\ge0$, where
    \[
        F_i(b)
        :=
        \sup_{\substack{h\in\mathcal H\\
            \expec[h(X)A_{i,c}]\le b}}
        \expec[h(X)A_{i,r}].
    \]
\end{enumerate}
\end{lemma}

Thus, among two-dimensional primitives with equal means,
garbling is characterized by fractional knapsack performance
across all budgets.

\proof{Proof.}
Proposition~\ref{prop:garbl_dec_val} gives
$1)\implies2)\implies3)$.
Since fractional knapsack is a GAP with $f(r)=r$ and
$B=(-\infty,b]$, we also have $3)\implies4)$.
It remains to prove $4)\implies1)$.

\medskip
\noindent
\textbf{Budget dominance implies garbling.}
Suppose $F_2(b)\le F_1(b)$ for every $b\ge0$.
We first show that $\forall\;\lambda\ge0$,
\[
    S_{A_i}(1,-\lambda)
    =
    \sup_{b\ge0}\{F_i(b)-\lambda b\}.
\]
Recall that $S_{A_i}(1,-\lambda)$ is defined as $\sup_h \expec[h(X)(A_{i,r}-\lambda A_{i,c})]$.
For any policy $h\in\mathcal H$, write
$r_h:=\expec[h(X)A_{i,r}]$ and
$c_h:=\expec[h(X)A_{i,c}]$.
The policy is feasible at budget $b=c_h$, so
$r_h\le F_i(c_h)$.
Consequently,
\[
    r_h-\lambda c_h
    \le F_i(c_h)-\lambda c_h
    \le \sup_{b\ge0}\{F_i(b)-\lambda b\}.
\]
Taking the supremum over $h\in\mathcal H$ gives
\[
    S_{A_i}(1,-\lambda)
    \le \sup_{b\ge0}\{F_i(b)-\lambda b\}.
\]
For the reverse inequality, fix a budget $b\ge0$.
Every policy feasible at this budget has $c_h\le b$.
Since $\lambda\ge0$,
\[
    r_h-\lambda b
    \le r_h-\lambda c_h
    \le S_{A_i}(1,-\lambda).
\]
Taking the supremum over policies feasible at budget $b$
yields
$F_i(b)-\lambda b\le S_{A_i}(1,-\lambda)$.
Taking the supremum over $b\ge0$ proves the reverse
inequality and hence the identity.

Finally, by the assumed budget dominance,
\[
\begin{aligned}
    S_{A_2}(1,-\lambda)
    &= \sup_{b\ge0}\{F_2(b)-\lambda b\}\\
    &\le \sup_{b\ge0}\{F_1(b)-\lambda b\}\\
    &= S_{A_1}(1,-\lambda),
\end{aligned}
\]
for every $\lambda\ge0$.
Choose $w=(w_1,w_2)\in\mathbb R_{++}^2$ such that
$\expec[w^\top A_1]=\expec[w^\top A_2]=1$,
which is possible because the primitives have the same
nonzero mean.
Let $\tau_i$ be the corresponding slope measures.
Suppose $W_i=(W_{i,r},W_{i,c})\sim\tau_i$.
Note that we have $0\le W_{i,r}\le 1/w_1$, and $\expec[W_{1,r}]=\expec[A_{1,r}] =\expec[A_{2,r}]=\expec[W_{2,r}]$.
For $0\le s<1/w_1$, we have
\begin{equation*}
\begin{aligned}
    \expec[(W_{i,r}-s)_+] &= \expec[w^\top A_i \ab(\frac{A_{i,r}}{w^\top A_i}-s)_+]\\
    &= \expec[\ab(A_{i,r} -s \cdot w^\top A_i)_+]\\
    &= \expec_\mu[((1-sw_1)A_{i,r}-sw_2A_{i,c})_+ ]\\
    &=
    (1-sw_1)
    S_{A_i}\left(1,-\frac{sw_2}{1-sw_1}\right).
\end{aligned}
\end{equation*}
Consequently,
$\expec[(W_{2,r}-s)_+]\le\expec[(W_{1,r}-s)_+]$
throughout this range.
For $s<0$, the two expectations agree by equality of means;
for $s\ge1/w_1$, both vanish.
The stop-loss characterization therefore yields
$W_{2,r}\preceq_{\mathrm{cx}}W_{1,r}$.

Since
$W_i = (W_{i,r},(1-w_1W_{i,r})/w_2)$ almost surely,
the slope vectors are affine functions of their first
coordinates.
It follows that $\tau_2\preceq_{\mathrm{cx}}\tau_1$.
By Strassen's theorem \citep{strassen_existence_1965},
there exists a martingale coupling
$\Gamma\in\Pi(\tau_2,\tau_1)$.
Theorem~\ref{thm:garble_iff_mg} then implies that
$A_2$ is a garbling of $A_1$.
\hfill\Halmos
\endproof

  \section{Proof of Theorem \ref{thm:garble_iff_mg}}
\label{apdx:proof_thm1}

Let $w$ be the common normalization vector of the theorem, so that $\expec[w^\top A_i]=1$. For $i=1,2$, define $\zeta_i:=w^\top A_i$, $\d\beta_i:=\zeta_i\,\d\mu$, and $Q_i:=A_i/\zeta_i$, $\beta_i$-almost surely.
Since $\expec[\zeta_i]=1$, each $\beta_i$ is a probability measure.
By Definition \ref{def:slope_measure}, $\tau_i = {Q_i}_{\#} \beta_i$. 
Moreover, notice that 
\begin{equation}
    \label{eq:a_mu_q_beta}
    A_i\,\d\mu=Q_i\,\d\beta_i,    
\end{equation}
as vector measures.
Indeed, this identity holds on $\{\zeta_i>0\}$ by construction, and the set $\{\zeta_i=0\}$ carries no $A_i\,\d\mu$ mass under the assumptions of the theorem.
In particular, $\expec[W]=\expec[A_i]$ for $W\sim\tau_i$.

\subsubsection*{Garbling implies a martingale coupling:}
Suppose $A_2$ is a garbling of $A_1$.
Then there exists a Markov kernel $K:\Omega \times \mcf \to [0,1]$ such that, for every bounded measurable $\varphi:\Omega \to\mathbb R$,
\begin{equation}
    \label{eq:phi_identity}
    \int_{\Omega}\varphi(y)A_2(y)\,\mu(\d y) = \int_{\Omega^2}\varphi(y)A_1(x)\,K(x,\d y)\,\mu(\d x).
\end{equation}
Premultiplying~\eqref{eq:phi_identity} by $w^\top$ and taking $\varphi=\mathbf 1_{\mathcal E}$ for $\mathcal E\in\mcf$ gives
\[
\begin{aligned}
\beta_2(\mathcal E)
&= \int_{\mathcal E} \zeta_2\; \d\mu\\
&= \int_{\mathcal E} w^\top A_2 \; \d\mu\\
&= \int_{\Omega}\int_{\mathcal E} w^\top A_1(x)\,K(x,\d y)\;\mu(\d x)\\
&= \int_{\Omega}K(x,\mathcal E)\, \zeta_1(x)\; \mu(\d x)\\
&= \int_{\Omega}K(x,\mathcal E) \; \beta_1(\d x).
\end{aligned}
\]
Define a probability measure $\varpi$ on $\Omega \times \Omega$ by
\[
\varpi(\d x,\d y):=K(y,\d x)\,\beta_1(\d y).
\]
The second marginal of $\varpi$ is $\beta_1$ by construction, and by the preceding display, the first marginal of $\varpi$ is $\beta_2$. 
Now define the coupling $\Gamma:=(Q_2,Q_1)_\#\varpi$.
Since $(Q_i)_\#\beta_i=\tau_i$ for $i=1,2$, $\Gamma$ is a coupling of $\tau_2$ and $\tau_1$.
Let $(W_2,W_1)\sim\Gamma$. We finally show that
\[
    \expec_\Gamma[W_1\mid W_2]=W_2.
\]
It is enough to show that, for every bounded measurable
$\varphi:\mathbb R^d_+\to\mathbb R$ (acting here on slope space rather than on $\Omega$),
$\expec_\Gamma[\varphi(W_2)W_1]
=\expec_\Gamma[\varphi(W_2)W_2]$.
Indeed,
\[
\begin{aligned}
    \expec_\Gamma[\varphi(W_2)W_1]
    &= \int_{\Omega^2}
        \varphi(Q_2(x))Q_1(y)\,\varpi(\d x,\d y)\\
    &= \int_{\Omega^2}
        \varphi(Q_2(x))Q_1(y)\,K(y,\d x)\,\beta_1(\d y)\\
    &= \int_{\Omega^2}
        \varphi(Q_2(x))A_1(y)\,K(y,\d x)\,\mu(\d y)\\
    &= \int_\Omega
        \varphi(Q_2(x))A_2(x)\,\mu(\d x)\\
    &= \int_\Omega
        \varphi(Q_2(x))Q_2(x)\,\beta_2(\d x)\\
    &= \expec_\Gamma[\varphi(W_2)W_2].
\end{aligned}
\]\vspace{1em}
The third and fifth equalities use~\eqref{eq:a_mu_q_beta}.
The fourth follows from~\eqref{eq:phi_identity}, applied to the bounded measurable function $\varphi\circ Q_2$ on $\Omega$.
This completes the first part of the proof.

\subsubsection*{A martingale coupling implies garbling:}

Conversely, suppose that $\Gamma\in\Pi(\tau_2,\tau_1)$ is a martingale coupling.
Thus, for $(W_2,W_1)\sim\Gamma$, we have $\expec_\Gamma[W_1\mid W_2]=W_2$.
Disintegrate $\Gamma$ with respect to its second marginal:
\[
    \Gamma(\d u_2,\d u_1)
    =
    \tau_1(\d u_1)\,\Gamma_{u_1}(\d u_2),
\]
for the corresponding disintegration kernel $\Gamma_{\,\cdot\,}$ on $\mathbb R_+^d$.
Also disintegrate $\beta_2$ with respect to $Q_2$.
Since $\Omega$ is standard Borel, there exists a Markov kernel
$\varrho:\mathbb R_+^d\times\mcf\to[0,1]$ such that
\[
    \beta_2(\mathcal E)
    =
    \int_{\mathbb R_+^d}\varrho(u,\mathcal E)\,\tau_2(\d u),
    \qquad \mathcal E\in\mcf,
\]
and $\varrho(u,Q_2^{-1}(\{u\}))=1$, $\tau_2$-almost surely.
Define
\[
    K(\omega,\mathcal E)
    :=
    \int_{\mathbb R_+^d}
    \varrho(u,\mathcal E)\Gamma_{Q_1(\omega)}(\d u).
\]
Here, $Q_1$ may be assigned any fixed measurable value on
$\{\zeta_1=0\}$, which carries no $A_1\,\d\mu$ mass.
Then $K:\Omega\times\mcf\to[0,1]$ is a Markov kernel.
We show that $K$ witnesses the garbling of $A_1$ into $A_2$.
Let $\varphi:\Omega\to\mathbb R$ be bounded and measurable,
and define
\[
    g(u_2)
    :=
    \int_\Omega\varphi(x)\varrho(u_2,\d x).
\]
Using the definition of $K$, \eqref{eq:a_mu_q_beta}, and
$(Q_1)_\#\beta_1=\tau_1$, we obtain
\[
\begin{aligned}
    \int_{\Omega^2}
    \varphi(x)A_1(y)\,K(y,\d x)\,\mu(\d y)
    &=
    \int_\Omega Q_1(y)
    \left[
        \int_{\mathbb R_+^d}
        g(u_2)\,\Gamma_{Q_1(y)}(\d u_2)
    \right]\beta_1(\d y)\\
    &=
    \int_{\mathbb R_+^d}\int_{\mathbb R_+^d}
    u_1g(u_2)\,\Gamma_{u_1}(\d u_2)\,\tau_1(\d u_1)\\
    &=
    \int_{\mathbb R_+^d\times\mathbb R_+^d}
    u_1g(u_2)\,\Gamma(\d u_2,\d u_1).
\end{aligned}
\]
By the martingale property,
\[
    \int u_1g(u_2)\,\d\Gamma
    =
    \int u_2g(u_2)\,\d\Gamma
    =
    \int_{\mathbb R_+^d}u_2g(u_2)\tau_2(\d u_2).
\]
Finally, since $\varrho(u_2,\cdot)$ is supported on
$Q_2^{-1}(\{u_2\})$,
\[
\begin{aligned}
    \int_{\mathbb R_+^d}u_2g(u_2)\tau_2(\d u_2)
    &=
    \int_{\mathbb R_+^d}\int_\Omega
    \varphi(x)Q_2(x)\,\varrho(u_2,\d x)\,\tau_2(\d u_2)\\
    &=
    \int_\Omega\varphi(x)Q_2(x)\,\beta_2(\d x)\\
    &=
    \int_\Omega\varphi(x)A_2(x)\,\mu(\d x).
\end{aligned}
\]
Thus $K$ satisfies the vector-measure pushforward condition
in Definition~\ref{defn:garbling}, completing the proof.
\hfill\Halmos\newpage

  \section{Directional Convex Order and Attainable-Set Containment}
\label{apdx:directional_cx}

\begin{proposition}[Allocation dominance and directional convex order]
\label{prop:directional_convex_order}
Let $A_1,A_2\in L^1(\mu;\R_+^d)$ be $X$-measurable, with the same nonzero mean. Choose a common $w\in\R^d_{++}$ such that $\expec[w^\top A_i]=1$, and let $U_i$ have distribution $\tau_{A_i}$. Then
\begin{equation}
\label{eq:directional_convex_order}
\mathcal Z(A_2)\subseteq\mathcal Z(A_1)
\quad\Longleftrightarrow\quad
q^\top U_2\preceq_{\mathrm{cx}}q^\top U_1
\quad\text{for every }q\in\R^d,
\end{equation}
where $\preceq_{\mathrm{cx}}$ denotes the scalar convex order.
\end{proposition}

\proof{Proof.}
Since $U_i$ takes values in $\Sigma_w$, it is bounded. Its mean is
\[
\expec[U_i]=\expec_{\beta_{A_i}}[Q_i]=\expec\bigl[(w^\top A_i)Q_i\bigr]=\expec\bigl[A_i\1\{w^\top A_i>0\}\bigr]=\expec[A_i],
\]
because $A_i\in\R_+^d$ and $w\in\R^d_{++}$ imply $A_i=0$ on $\{w^\top A_i=0\}$. Hence $\expec[U_1]=\expec[U_2]$.

By~\eqref{eq:support_slope_representation}, $S_{A_i}(v)=\expec[(v^\top U_i)_+]$ for every $v\in\R^d$. Since $w^\top U_i=1$, every pair $(q,t)\in\R^d\times\R$ satisfies $(q-tw)^\top U_i=q^\top U_i-t$, and every $v\in\R^d$ is of this form (take $q=v$, $t=0$). Combined with Proposition~\ref{prop:operational_support}, this gives
\begin{equation}
\label{eq:dcx_stoploss}
\mathcal Z(A_2)\subseteq\mathcal Z(A_1)
\iff
\expec[(q^\top U_2-t)_+]\le\expec[(q^\top U_1-t)_+]
\quad\text{for all }q\in\R^d,\ t\in\R.
\end{equation}

($\Leftarrow$) If $q^\top U_2\preceq_{\mathrm{cx}}q^\top U_1$, applying the definition of the convex order to the convex function $x\mapsto(x-t)_+$ gives the right-hand side of~\eqref{eq:dcx_stoploss}.

($\Rightarrow$) Fix $q$ and let $Z_i=q^\top U_i$. Both are supported in a compact interval $[m,M]$ and have the same mean. Let $\varphi:\R\to\R$ be convex, with right derivative $\varphi'_+$ and associated nonnegative measure $\nu$ on $(m,M)$ given by $\nu((a,b])=\varphi'_+(b)-\varphi'_+(a)$. For $x\in[m,M]$,
\[
\varphi(x)=\varphi(m)+\varphi'_+(m)(x-m)+\int_{(m,M)}(x-s)_+\,\nu(\d s).
\]
Taking expectations, the first two terms agree for $Z_1$ and $Z_2$ because their means agree, and the integral term is weakly larger for $Z_1$ by~\eqref{eq:dcx_stoploss} and Tonelli's theorem. Hence $\expec[\varphi(Z_2)]\le\expec[\varphi(Z_1)]$, that is, $Z_2\preceq_{\mathrm{cx}}Z_1$.
\Halmos
\endproof

  \section{Proof of Lemma \ref{lemma:can_couple}}
\label{apdx:proof_of_can_couple}

Write $\zeta:=w^\top A$ and $\hat\zeta:=w^\top\hat A$.
By assumption, $\expec[\zeta]=1$, so
$\d\beta_A=\zeta\,\d\mu$ defines a probability measure.
Moreover, $\hat\zeta=\expec[\zeta\mid\mathcal G]$ and
$\expec[\hat\zeta]=1$, so
$\d\beta_{\hat A}=\hat\zeta\,\d\mu$ also defines a probability
measure.
For every $\mathcal E\in\mathcal G$,
\[
    \beta_A(\mathcal E)
    =
    \expec[\mathbf1_{\mathcal E}\,\zeta]
    =
    \expec[\mathbf1_{\mathcal E}\,\hat\zeta]
    =
    \beta_{\hat A}(\mathcal E).
\]
Thus $\beta_A$ and $\beta_{\hat A}$ agree on $\mathcal G$.
Since $\hat Q$ is $\mathcal G$-measurable, it follows that
$\hat Q_\#\beta_A=\hat Q_\#\beta_{\hat A}=\tau_{\hat A}$.
Also, $Q_\#\beta_A=\tau_A$ by definition.
Consequently,
$\Gamma_{\mathrm{can}}=(\hat Q,Q)_\#\beta_A$
has marginals $(\tau_{\hat A},\tau_A)$.
It remains to establish the martingale property.
The conditional-expectation formula under a change of measure
gives
\[
    \expec_{\beta_A}[Q\mid\mathcal G]
    =
    \frac{\expec_\mu[\zeta Q\mid\mathcal G]}
         {\expec_\mu[\zeta\mid\mathcal G]}
    =
    \frac{\expec_\mu[A\mid\mathcal G]}{\hat\zeta}
    =
    \hat Q.
\]
The denominator is positive by assumption.
Since $\sigma(\hat Q)\subseteq\mathcal G$, the tower property
therefore yields
\[
    \expec_{\beta_A}[Q\mid\hat Q]=\hat Q.
\]
Equivalently, for $(\hat W,W)\sim\Gamma_{\mathrm{can}}$,
$\expec_\Gamma[W\mid\hat W]=\hat W$.
Thus $\Gamma_{\mathrm{can}}$ is the claimed martingale coupling.
\hfill\Halmos

  \section{Proof of Proposition~\ref{prop:nmse_integrated_support}}
\label{appdx:proof_nmse_integrated_support}

Throughout, let $\Phi(a):=\|a\|_2^2/(w^\top a)$ for $a\in\R_+^d$ with $w^\top a>0$, and $\Phi(0):=0$; this is the perspective of $\phi(u)=\|u\|_2^2$.
For $a$ with $w^\top a>0$, write $q_a:=a/(w^\top a)\in\Sigma_w$.
Since $w_j u_j\le w^\top u=1$ for $u\in\Sigma_w$, every $u\in\Sigma_w$ satisfies $0\le u_j\le 1/w_j$ and $\|u\|_2^2\le c_w:=\max_j w_j^{-2}$.

\paragraph{Step 1: A support-function representation of $\Phi$.}
Let $B\in L^1(\mu;\R_+^d)$ be $X$-measurable. We show that
\begin{equation}
\label{eq:phi_support_identity}
\expec[\Phi(B)]=2\sum_{j=1}^d\int_0^{1/w_j}S_B(e_j-tw)\,\d t .
\end{equation}
Fix $b\in\R_+^d$ with $w^\top b>0$ and let $u=q_b$. For $t\in[0,1/w_j]$,
\[
\bigl((e_j-tw)^\top b\bigr)_+=(w^\top b)\,(u_j-t)_+ ,
\]
and since $u_j\le 1/w_j$,
\[
2\sum_{j=1}^d\int_0^{1/w_j}\bigl((e_j-tw)^\top b\bigr)_+\,\d t
=(w^\top b)\sum_{j=1}^d 2\int_0^{u_j}(u_j-t)\,\d t
=(w^\top b)\|u\|_2^2=\Phi(b).
\]
Both sides vanish when $b=0$.
Applying this identity to $b=B$, taking expectations, and exchanging the expectation and the integral by Tonelli's theorem yields~\eqref{eq:phi_support_identity}, because $S_B(q)=\expec[(q^\top B)_+]$ by~\eqref{eq:allocation_support}.
Both sides are finite, since $\Phi(B)\le c_w\,w^\top B$.

\paragraph{Step 2: Integrated support representation.}
By Lemma~\ref{lemma:can_couple}, $\expec_{\beta_A}[Q\mid\mathcal G]=\hat Q$, and $Q$ and $\hat Q$ are bounded.
Expanding the square therefore gives
\[
L=\expec_{\beta_A}\bigl[\|Q-\hat Q\|_2^2\bigr]
=\expec_{\beta_A}\bigl[\|Q\|_2^2\bigr]-\expec_{\beta_A}\bigl[\|\hat Q\|_2^2\bigr].
\]
The first term equals $\expec[(w^\top A)\|Q\|_2^2]=\expec[\Phi(A)]$.
For the second, $\hat Q$ is $\mathcal G$-measurable and bounded, and $\expec[w^\top A\mid\mathcal G]=w^\top\hat A$, so
\[
\expec_{\beta_A}\bigl[\|\hat Q\|_2^2\bigr]
=\expec\bigl[(w^\top A)\|\hat Q\|_2^2\bigr]
=\expec\bigl[(w^\top\hat A)\|\hat Q\|_2^2\bigr]
=\expec[\Phi(\hat A)].
\]
Hence $L=\expec[\Phi(A)]-\expec[\Phi(\hat A)]$.
Since $\hat A=\expec[A\mid\mathcal G]$ with $\mathcal G\subseteq\sigma(X)$, both $A$ and $\hat A$ are $X$-measurable, and applying~\eqref{eq:phi_support_identity} to $B=A$ and $B=\hat A$ yields~\eqref{eq:nmse_integrated_support}.

\paragraph{Step 3: Monotonicity for calibrated predictors.}
For $a$ with $w^\top a>0$, direct computation gives $\nabla\Phi(a)=2q_a-\|q_a\|_2^2\,w$ and $\nabla\Phi(a)^\top a=\Phi(a)$, so for every $y\in\R_+^d$,
\[
\Phi(y)-\Phi(a)-\nabla\Phi(a)^\top(y-a)
=(w^\top y)\bigl(\|q_y\|_2^2-2q_a^\top q_y+\|q_a\|_2^2\bigr)
=\ell_{\mathrm{NMSE}}(y,a),
\]
where both sides vanish when $y=0$.
Fix $i\in\{1,2\}$.
On $\{w^\top A_i=0\}$ we have $A_i=0$, so calibration gives $\expec[Y\mid A_i]=0$ there, and since $Y\ge0$, $Y=0$ almost surely on this event; both $\ell_{\mathrm{NMSE}}(Y,A_i)$ and $\Phi(Y)-\Phi(A_i)$ then vanish.
On $\{w^\top A_i>0\}$, $\nabla\Phi(A_i)$ is $\sigma(A_i)$-measurable and bounded, and $\expec[Y-A_i\mid A_i]=0$, so $\expec\bigl[\nabla\Phi(A_i)^\top(Y-A_i)\1\{w^\top A_i>0\}\bigr]=0$.
Consequently,
\[
\expec[\ell_{\mathrm{NMSE}}(Y,A_i)]=\expec[\Phi(Y)]-\expec[\Phi(A_i)],
\]
where $\expec[\Phi(Y)]\le c_w\,\expec[w^\top Y]<\infty$.
If $\mathcal Z(A_2)\subseteq\mathcal Z(A_1)$, Proposition~\ref{prop:operational_support} gives $S_{A_2}(q)\le S_{A_1}(q)$ for every $q\in\R^d$, and~\eqref{eq:phi_support_identity} gives $\expec[\Phi(A_2)]\le\expec[\Phi(A_1)]$.
Therefore $\expec[\ell_{\mathrm{NMSE}}(Y,A_1)]\le\expec[\ell_{\mathrm{NMSE}}(Y,A_2)]$, which is~\eqref{eq:nmse_operational_monotonicity}.
\hfill\Halmos

  \section{Proof of Theorem~\ref{thm:gap_regret}}
\label{appdx:proof_gap_regret}

\subsection{Bounding Representation Regret with Scalarized Regret}
\label{appdx:bound_reg_dk}

Write $Z:=\mathcal Z(A)$ and $\hat Z:=\mathcal Z(\hat A)$, and define the scalarized discrepancy
\begin{equation}
\label{eq:dk_defn}
    \mathcal D_\star(A,\hat A):=\sup_{\substack{q\in P^\star\\\|q\|_2=1}}\bigl\{S_A(q)-S_{\hat A}(q)\bigr\},
\end{equation}
the largest loss in scalarized allocation value over unit directions in $P^\star$. Set $\varepsilon:=\mathcal D_\star(A,\hat A)$.
By Proposition~\ref{prop:garbl_dec_val}, $\hat Z\subseteq Z$, and hence $V_{f,B}(\hat A)\le V_{f,B}(A)$.
We prove that $V_{f,B}(A)-V_{f,B}(\hat A)\le C_{\mathrm{GAP}}\varepsilon$, where $C_{\mathrm{GAP}}=M_f\sqrt{1+(R/\eta)^2}$.

\subsubsection*{Step 1: Support-function control gives approximate cone domination}

Recall $P:=P_1\times(-P_2)$ and its dual $P^\star$ from \eqref{eq:dual_cone}, and define
\[
    \mathcal C_\varepsilon:=\hat Z-P+\mathbb B_{d}(0,\varepsilon).
\]
As shown in the proof of Lemma~\ref{lem:threshold}, the attainable sets $Z$ and $\hat Z$ are compact and convex.
Since $P$ is closed and convex and $\hat Z+\mathbb B_{d}(0,\varepsilon)$ is compact and convex, $\mathcal C_\varepsilon$ is closed and convex.
We claim that
\begin{equation}
\label{eq:gap_approx_domination}
    Z\subseteq \mathcal C_\varepsilon.
\end{equation}
Indeed, for $q\in P^\star$, the support function of $\mathcal C_\varepsilon$ is
\[
    S_{\mathcal C_\varepsilon}(q)=S_{\hat A}(q)+\varepsilon\|q\|,
\]
because $\sup_{p\in P}(-q^\top p)=0$.
By the definition of $\varepsilon$ and positive 1-homogeneity of support functions, $\forall q\in P^\star$,
\[
    S_A(q)\le S_{\hat A}(q)+\varepsilon\|q\|
\]
For $q\notin P^\star$, there exists $p\in P$ with $q^\top p<0$, so $S_{\mathcal C_\varepsilon}(q)=+\infty$.
Thus $S_A(q)\le S_{\mathcal C_\varepsilon}(q)$ for every $q\in\mathbb R^{d}$.
The separating-hyperplane theorem now gives~\eqref{eq:gap_approx_domination}.

Let $z^\star=(r^\star,c^\star)\in Z$ be an optimal feasible aggregate for the GAP with primitive $A$.
Such an aggregate exists because the feasible set is nonempty and compact and $f$ is continuous.
By~\eqref{eq:gap_approx_domination}, there exist $\tilde z=(\tilde r,\tilde c)\in\hat Z$, $p_r\in P_1$, $p_c\in P_2$, and $e=(e_r,e_c)$ with $\|e\|\le\varepsilon$ such that
\begin{equation}
\label{eq:gap_approx_aggregate}
    \tilde r=r^\star+p_r-e_r,
    \qquad
    \tilde c=c^\star-p_c-e_c.
\end{equation}

If $\varepsilon=0$, then $\tilde c=c^\star-p_c\in B$ by $P_2$-downward closure and $f(\tilde r)\ge f(r^\star)$ by $P_1$-monotonicity.
Consequently, $V_{f,B}(\hat A)=V_{f,B}(A)$. 
If $\varepsilon>\eta$, feasibility of $z_0$ and the Lipschitz property give
\[
\begin{aligned}
    V_{f,B}(A)-V_{f,B}(\hat A)
    &\le f(r^\star)-f(r_0)\\
    &\le M_f\|r^\star-r_0\|\\
    &\le M_fR\\
    &\le M_f\sqrt{1+(R/\eta)^2}\,\varepsilon.
\end{aligned}
\]
where the last inequality follows from $\varepsilon > \eta$. 
It therefore remains to consider $0<\varepsilon\le\eta$.

\subsubsection*{Step 2: Restore feasibility using the interior aggregate}

Write $\varepsilon_r:=\|e_r\|$ and $\varepsilon_c:=\|e_c\|$, so that $\varepsilon_r^2+\varepsilon_c^2\le\varepsilon^2$.
Define
\[
    \theta:=\frac{\varepsilon_c}{\eta+\varepsilon_c},
    \qquad
    z_\theta:=(1-\theta)\tilde z+\theta z_0.
\]
By convexity of $\hat Z$, we have $z_\theta\in\hat Z$.
If $\varepsilon_c=0$, then $\theta=0$ and $c_\theta=\tilde c=c^\star-p_c\in B$.
If $\varepsilon_c>0$, then~\eqref{eq:gap_approx_aggregate} gives
\[
    c_\theta
    =
    (1-\theta)(c^\star-p_c)
    +
    \theta\left(c_0-\frac{\eta}{\varepsilon_c}e_c\right).
\]
$c^\star-p_c$ belongs to $B$ by $P_2$-downward closure.
The second belongs to $\mathbb B_{d_c}(c_0,\eta)\subseteq B$ because $\|(\eta/\varepsilon_c)e_c\|=\eta$.
Convexity of $B$ therefore implies $c_\theta\in B$.
Thus $z_\theta$ is feasible for the GAP with primitive $\hat A$.

\subsubsection*{Step 3: Bound the reward loss}

Define
\[
    \bar r_\theta
    :=
    (1-\theta)(r^\star-e_r)+\theta r_0.
\]
By~\eqref{eq:gap_approx_aggregate}, $r_\theta=\bar r_\theta+(1-\theta)p_r$.
Since $f$ is $P_1$-increasing, $f(r_\theta)\ge f(\bar r_\theta)$.

Both $r^\star$ and $r_0$ belong to $\mathcal R_A$, which is convex.
Moreover, $(1-\theta)\|e_r\|\le\varepsilon_r\le\varepsilon\le\eta$.
Consequently, $\bar r_\theta\in\mathcal R_A+\mathbb B_{d_r}(0,\eta)$, so the Lipschitz bound applies to $r^\star$ and $\bar r_\theta$.
Using feasibility of $z_\theta$, we obtain
\[
\begin{aligned}
    V_{f,B}(A)-V_{f,B}(\hat A)
    &\le f(r^\star)-f(r_\theta)\\
    &\le f(r^\star)-f(\bar r_\theta)\\
    &\le M_f\|r^\star-\bar r_\theta\|\\
    &\le M_f\left[\theta\|r^\star-r_0\|+(1-\theta)\|e_r\|\right]\\
    &\le M_f\left[\theta R+(1-\theta)\varepsilon_r\right]\\
    &=M_f\frac{R\varepsilon_c+\eta\varepsilon_r}{\eta+\varepsilon_c}\\
    &\le M_f\left(\varepsilon_r+\frac R\eta \varepsilon_c\right)\\
    &\le M_f\sqrt{1+(R/\eta)^2}\sqrt{\varepsilon_r^2+\varepsilon_c^2}\\
    &\le C_{\mathrm{GAP}}\varepsilon.
\end{aligned}
\]
The penultimate inequality is Cauchy--Schwarz.
Substituting $\varepsilon=\mathcal D_\star(A,\hat A)$ establishes
\begin{equation}
\label{eq:gap_support_transfer}
    0\le V_{f,B}(A)-V_{f,B}(\hat A)
    \le C_{\mathrm{GAP}}\mathcal D_\star(A,\hat A).
\end{equation}

\subsection{Bounding Scalarized Regret with Excess Risk}
\label{sec:proof_dk_l}

Throughout this subsection, expectations are taken under $\Gamma_{\mathrm{can}}$ unless another measure is specified.
Let $(\hat W,W)\sim\Gamma_{\mathrm{can}}$ and define $\delta:=W-\hat W$.
By Lemma~\ref{lemma:can_couple}, $\expec[\delta\mid\hat W]=0$.
For the quadratic potential $\phi(u)=u^\top u$, the canonical loss identity gives
\[
    L=\expec_\mu[D_\Phi(A,\hat A)]
    =\expec\|\delta\|^2.
\]
Also, the marginal identities imply that
\[
    S_A(q)-S_{\hat A}(q) = \expec[(q^\top W)_+-(q^\top\hat W)_+].
\]

We begin with an elementary identity for the hinge function.

\begin{lemma}[Hinge decomposition]
\label{lem:hinge_decomposition}
For all $x,y\in\mathbb R$,
\begin{equation}
\label{eq:hinge_decomposition}
    (x)_+-(y)_+
    =
    (x-y)\mathbf1\{y>0\}+\rho(x,y),
\end{equation}
where $\rho(x,y):=|x|\mathbf1\{\mathbf1\{x>0\}\ne\mathbf1\{y>0\}\}$.
Moreover,
\[
    0\le\rho(x,y)
    \le |x-y|\mathbf1\{|x|\le|x-y|\}.
\]
\end{lemma}

The identity follows by considering the four possibilities for $\mathbf1\{x>0\}$ and $\mathbf1\{y>0\}$.
When these indicators differ, $|x|\le|x-y|$, which gives the inequality.

Fix $q\in P^\star$ with $\|q\|=1$.
Applying Lemma~\ref{lem:hinge_decomposition} with $x=q^\top W$ and $y=q^\top\hat W$ gives
\[
    S_A(q)-S_{\hat A}(q)
    =
    \underbrace{\expec\left[(q^\top\delta)
        \mathbf1\{q^\top\hat W>0\}\right]}_{\mathrm{(I)}}
    +
    \underbrace{\expec[\rho(q^\top W,q^\top\hat W)]}_{\mathrm{(II)}}.
\]

\subsubsection*{Step 1: The linear term vanishes}

The indicator $\mathbf1\{q^\top\hat W>0\}$ is $\sigma(\hat W)$-measurable and bounded.
Since $\expec[\delta\mid\hat W]=0$, the tower property gives $\mathrm{(I)}=0$.
Consequently,
\begin{equation}
\label{eq:scalarized_disagreement}
    S_A(q)-S_{\hat A}(q)
    =
    \expec\left[
        |q^\top W|
        \mathbf1\left\{
            \mathbf1\{q^\top W>0\}
            \ne
            \mathbf1\{q^\top\hat W>0\}
        \right\}
    \right].
\end{equation}
Thus the scalarized value loss is exactly the expected absolute margin on the set where the true and predicted threshold decisions disagree.

\subsubsection*{Step 2: Only slopes near the boundary contribute}

Let $\mathcal E_q:=\{\mathbf1\{q^\top W>0\}\ne\mathbf1\{q^\top\hat W>0\}\}$ denote the disagreement event.
On $\mathcal E_q$, one margin is positive and the other is nonpositive, so
\[
    |q^\top\delta|
    =
    |q^\top W-q^\top\hat W|
    =
    |q^\top W|+|q^\top\hat W|
    \ge |q^\top W|.
\]
Since $\|q\|=1$, Cauchy--Schwarz gives $|q^\top\delta|\le\|\delta\|$.
Therefore $\mathcal E_q\subseteq\{|q^\top W|\le\|\delta\|\}$, and
\begin{equation}
\label{eq:scalarized_boundary_bound}
    S_A(q)-S_{\hat A}(q)
    \le
    \expec\left[
        \|\delta\|\mathbf1\{|q^\top W|\le\|\delta\|\}
    \right].
\end{equation}
In particular, without any margin assumption,
\[
    S_A(q)-S_{\hat A}(q)
    \le\expec\|\delta\|
    \le\sqrt{\expec\|\delta\|^2}
    =\sqrt L.
\]
Taking the supremum over unit directions $q\in P^\star$ yields $\mathcal D_\star(A,\hat A)\le\sqrt L$.

\subsubsection*{Step 3: Apply the slope margin condition}

Suppose that $A$ satisfies $\mathrm M_\alpha(C)$ for some $\alpha>0$.
If $L=0$, then $\delta=0$ almost surely and both support-function bounds hold immediately.
Assume henceforth that $L>0$.

Fix $s>0$ and split the expectation in~\eqref{eq:scalarized_boundary_bound} according to whether $\|\delta\|>s$.
On the event $\{\|\delta\|\le s\}$, the condition $|q^\top W|\le\|\delta\|$ implies $|q^\top W|\le s$.
Hence
\[
\begin{aligned}
    S_A(q)-S_{\hat A}(q)
    &\le
    \expec\left[\|\delta\|\mathbf1\{\|\delta\|>s\}\right]
    +
    \expec\left[\|\delta\|\mathbf1\{|q^\top W|\le s\}\right]\\
    &\le
    \frac{L}{s}
    +
    \sqrt L\,
    \sqrt{\tau_A\bigl(\{u\in \Sigma_w:|q^\top u|\le s\}\bigr)}\\
    &\le
    \frac{L}{s}+\sqrt{LC}\,s^{\alpha/2}.
\end{aligned}
\]
The second inequality uses $\|\delta\|\mathbf1\{\|\delta\|>s\}\le\|\delta\|^2/s$ for the first term and Cauchy--Schwarz for the second.
The last inequality follows from $\mathrm M_\alpha(C)$.

\subsubsection*{Step 4: Optimize the bound and conclude}

Define $g(s):=L/s+\sqrt{LC}\,s^{\alpha/2}$.
Its unique minimizer over $s>0$ is
\[
    s^\star
    =
    \left(\frac2\alpha\right)^{\frac{2}{2+\alpha}}
    \left(\frac LC\right)^{\frac{1}{2+\alpha}}.
\]
At this point, the first-order condition gives
\[
    \frac{L}{s^\star}
    =
    \frac\alpha2\sqrt{LC}\,(s^\star)^{\alpha/2}.
\]
Consequently,
\[
\begin{aligned}
    g(s^\star)
    &=
    \left(1+\frac2\alpha\right)\frac{L}{s^\star}\\
    &=
    \left(1+\frac2\alpha\right)
    \left(\frac\alpha2\right)^{\frac{2}{2+\alpha}}
    C^{\frac{1}{2+\alpha}}
    L^{\frac{1+\alpha}{2+\alpha}}\\
    &=
    \kappa_\alpha(C)L^{\frac{1+\alpha}{2+\alpha}}.
\end{aligned}
\]
The bound is uniform over unit directions $q\in P^\star$, so
\[
    \mathcal D_\star(A,\hat A)
    \le\kappa_\alpha(C)L^{\frac{1+\alpha}{2+\alpha}}.
\]
Combining this inequality and $\mathcal D_\star(A,\hat A)\le\sqrt L$ with~\eqref{eq:gap_support_transfer} proves both claims of Theorem~\ref{thm:gap_regret}.
\hfill\Halmos

\paragraph{Two-dimensional primitives.} When $d=2$, $\Sigma_w$ is a line segment, and as $q$ ranges over the unit vectors of $P^\star$, the threshold $\{u:q^\top u=0\}$ moves across the entire segment. Covering the segment by intervals of length $s$ shows that one of them carries $\tau_A$-mass of order $s$, so the left-hand side of~\eqref{eq:slope_margin_condition} is at least of order $s$, and $\mathrm M_\alpha(C)$ can hold only with $\alpha\le1$.

\section{Selecting the Normalization Vector}
\label{appdx:sensitivity_analysis}

When the intended allocation problem is known, the normalization vector $w$ can be tailored to it. By Lemma~\ref{lem:threshold}, an optimal policy serves an item with conditional mean vector $a$ when $q_\star^\top a>0$ and rejects it when $q_\star^\top a<0$, where the direction $q_\star=(t_\star,-\lambda_\star)\in P^\star$ is determined by the objective and constraints. Prediction errors therefore matter most for items whose compositions lie near the boundary $\{a:q_\star^\top a=0\}$, and we select $w$ to concentrate the sensitivity of \nmse on these items. Since replacing $w$ by $cw$ for $c>0$ divides $\ell_{\mathrm{NMSE}}$ by $c$, only the direction of $w$ matters; we normalize $\sum_jw_j=1$ and write $w=(p,1-p)$ when $d=2$.

\subsection{Sensitivity of the Loss}

Consider an item with reward-resource vector $a\in\R^d_{++}$ and a prediction $\tilde a$ with multiplicative errors, $\tilde a_j=a_je^{\delta_j}$, where $\delta_1,\dots,\delta_d$ are independent with mean zero and variance $\sigma^2$. By Lemma~\ref{lem:bregman_split}, $\ell_{\mathrm{NMSE}}(a,\tilde a)$ is the item's contribution to the excess risk. With the projection $\Pi_a:=I-a\,w^\top/(w^\top a)$, the Jacobian of $v\mapsto v/(w^\top v)$ at $a$ is $\Pi_a/(w^\top a)$, and since $\tilde a=a+\diag(a)\,\delta+O(\|\delta\|_2^2)$, a second-order expansion of~\eqref{eq:nmse_loss_fn} gives
\[
  \ell_{\mathrm{NMSE}}(a,\tilde a)=\frac{\|\Pi_a\diag(a)\,\delta\|_2^2}{w^\top a}+O(\|\delta\|_2^3),
  \qquad
  \expec_\delta\bigl[\ell_{\mathrm{NMSE}}(a,\tilde a)\bigr]\approx\sigma^2s_w(a),
\]
where the \emph{sensitivity} of the loss at $a$ is
\begin{equation}
  \label{eq:nmse_sensitivity}
  s_w(a):=\frac{\|\Pi_a\diag(a)\|_F^2}{w^\top a}
  =\frac{1}{w^\top a}\left[\|a\|_2^2-\frac{2\sum_jw_ja_j^3}{w^\top a}+\frac{\|a\|_2^2\sum_jw_j^2a_j^2}{(w^\top a)^2}\right].
\end{equation}
The closed form follows from $\Pi_a\diag(a)=\diag(a)-a\,(w\circ a)^\top/(w^\top a)$, where $\circ$ denotes the elementwise product.

\subsection{Selection Procedure}

A prediction error changes the allocation of an item only if it moves the item across the boundary. Accuracy near the boundary therefore reduces regret, while sensitivity spent on items far from it competes with that accuracy. Given training outcomes $y_1,\dots,y_n\in\R^d_{++}$, we select $w$ to maximize the share of sensitivity that falls near the boundary,
\[
  J(w):=\frac{\sum_{i=1}^nk_i\,s_w(y_i)}{\sum_{i=1}^ns_w(y_i)},
\]
where $k_i\in(0,1]$ is a boundary kernel that measures how close observation $i$ lies to the boundary. The sensitivity depends on $w$ but not on $q_\star$, while the kernel depends on $q_\star$ but not on $w$.

\paragraph{Step 1: Decision direction.}
The direction $q_\star$ depends on the population and the allocation problem but not on the predictive model, so it can be estimated from the training outcomes alone. In Lagrangian selection~\eqref{eq:lagrangian_experiment}, $q_\star=(1,-\lambda)$ is known. Otherwise, we solve the allocation problem once with the training observations in place of an evaluation instance, keeping the capacity as a share of total resource requirements in fractional knapsack and the per-item averages of~\eqref{eq:mgkk_experiment_objective} in the ICU problem, and read off $\hat q=(1,-\hat\lambda)$ as in Lemma~\ref{lem:threshold}. In fractional knapsack, $\hat\lambda$ is the reward-resource ratio at which items ranked by $y_{i1}/y_{i2}$ exhaust the capacity. In the ICU problem, $\hat q$ is proportional to the gradient of the objective with respect to an item's reward and resource requirement at the optimal aggregates $(\hat z_r,\hat z_c)$, so that
\[
  \hat\lambda=\frac{\Lambda\,\hat z_r\,\partial_z\operatorname{ErlB}(N,\hat z_c)}{1-\operatorname{ErlB}(N,\hat z_c)}.
\]

\paragraph{Step 2: Boundary kernel.}
For each training observation, compute the scale-free margin and a Gaussian weight,
\[
  m_i:=\frac{\hat q^\top y_i}{\|y_i\|_2},\qquad
  k_i:=\exp\Bigl(-\frac{m_i^2}{2\nu^2}\Bigr),
\]
with the bandwidth $\nu$ chosen so that the weights have effective sample size $(\sum_ik_i)^2/\sum_ik_i^2$ equal to 10\% of the training observations. The margin depends only on the composition of $y_i$, and fixing the effective sample size makes the weights invariant to the scale of $\hat q$.

\paragraph{Step 3: Maximization and training.}
Because $s_{cw}=s_w/c$, $J$ is invariant to the scale of $w$, so we maximize it over $\theta=\log w$ with $\theta_d=0$ and $|\theta_j|\le\log10^5$. The gradient
\[
  \nabla_wJ(w)=\frac{\sum_i\bigl(k_i-J(w)\bigr)\,\nabla_ws_w(y_i)}{\sum_is_w(y_i)}
\]
has a direct reading: observations with above-average kernel weight move $w$ toward increasing their sensitivity, and the selected $\hat w$ balances the two groups. When $d=2$, $J$ depends on $w$ only through $p/(1-p)$, and a one-dimensional search suffices. The predictive model is then trained with \nmse using $\hat w$.

\subsection{Error Model}

The multiplicative model is the case $\vartheta=1$ of the family $\tilde a_j=a_j+a_j^{\vartheta}\delta_j$, under which the sensitivity becomes $\operatorname{tr}\bigl(\Pi_a\diag(a)^{2\vartheta}\Pi_a^\top\bigr)/(w^\top a)$; more generally, $\diag(a)^{2\vartheta}$ can be replaced by any estimated error covariance. We estimate $\vartheta$ for each coordinate from held-out predictions, as one plus the least-squares slope of the logarithm of the within-bin standard deviation of $\log\tilde a_j-\log y_j$ on the logarithm of the mean prediction, over 20 quantile bins of $\tilde a_j$. Table~\ref{tab:error_model} shows that the estimates lie between 0.72 and 1.02 in all synthetic problems, supporting the multiplicative model. The procedure also performs well when the model is misspecified: in the ICU application, where the reward is a bounded severity percentile and its errors are far from multiplicative, the selected normalization attains the lowest regret in all nine settings (Table~\ref{tab:results_mimic}).

\begin{table}[ht]
  \centering
  \caption{Estimated error exponents $\hat\vartheta$ for rewards and resource requirements ($\vartheta=1$: multiplicative
    errors; $\vartheta=0$: additive errors), \nmse with $w\propto(1,1)$, mean (standard error) over 10 repetitions or
    cross-validation folds. Synthetic problems: the neural network and data of
    Section~\ref{subsec:synthetic_experiments}, with resource requirements predicted (partial-use and
    covariate-ratio) or known (sinusoidal and polynomial). Covariate-ratio, large sample: the forest setting of
    Section~\ref{subsec:selecting_w}. ICU: the forests of Section~\ref{subsec:icu_mg11_experiments}, trained
  on outcomes rescaled to unit means.}
  \label{tab:error_model}
  \small
  \begin{tabular}{@{}llcc@{}}
    \toprule
    Problem & Predictor & $\hat\vartheta$, reward & $\hat\vartheta$, resource \\
    \midrule
    Partial-use & neural network & 1.02 (0.03) & 0.99 (0.03) \\
    Covariate-ratio & neural network & 0.99 (0.01) & 1.01 (0.01) \\
    Sinusoidal & neural network & 0.78 (0.02) & known \\
    Polynomial & neural network & 0.97 (0.01) & known \\
    Covariate-ratio, large sample & random forest & 1.01 (0.00) & 0.72 (0.03) \\
    ICU (MIMIC-IV) & random forest & $-$0.85 (0.05) & 1.41 (0.04) \\
    \bottomrule
  \end{tabular}
\end{table}

\subsection{Experiments}
\label{appdx:select_w_experiments}

\paragraph{Setup.} We use fractional knapsack with predicted resource requirements~\eqref{eq:knapsack_experiment},
with capacity $\bar C$ equal to 2\%, 5\%, 10\%, 25\%, 50\% or 75\% of the total resource requirement of the test items.
The random forest is evaluated on the covariate-ratio model~\eqref{eq:covariate_ratio_dgp}
with noisy recorded resource requirements, and the neural network on the partial-use
model~\eqref{eq:partial_use_dgp}. Each of 100 repetitions draws 30,000 observations, uses 20,000 for training and
10,000 for evaluation, and normalizes both coordinates to unit mean. In each repetition we train \nmse with the eleven
fixed normalizations $w\propto(p,1-p)$, $p\in\{0,0.05,0.1,0.2,0.35,0.5,0.65,0.8,0.9,0.95,1\}$, and with the
normalization selected at each capacity, maximizing $J$ over a grid of 401 values of $\log\big(p/(1-p)\big)$ in
$[-\log10^5,\log10^5]$ refined around the best grid point. Each fixed-normalization model is evaluated at every
capacity. The neural network has the architecture and training settings of Appendix~\ref{appdx:synthetic_training}
and is trained and selected as described there, without calibration, which would leave the ranking and the allocation
unchanged; within a repetition, all normalizations start from the same initial weights and use the same sequence of
mini-batches. The random forest has 20 trees grown on bootstrap samples with the \nmse split criterion and at least
100 observations per leaf; its predictions average the leaf means of the outcome vectors across trees.

\paragraph{Results.} Table~\ref{tab:select_w_full} reports the mean test regret of every normalization. With forests, the best fixed normalization moves from $p=0$--$0.1$ at capacities up to 10\% to $p=0.65$--$0.8$ at 25\% and above, and the selected $p$ follows it, with medians from 0.00 to 0.99. The choice matters most at tight capacities, where uniform normalization is 0.9 to 2.0 percentage points above the best fixed normalization; the selected normalization closes 82\% to 99\% of this gap without any search over normalizations. With the neural network, \nmse is robust to the normalization: at every capacity the fixed normalizations lie within 0.2 percentage points of one another, and the selected normalization is within 0.15 points of the best. At loose capacities the threshold lies among items with low reward per unit of resource, and the procedure selects large values of $p$ (medians up to 0.99 for forests and 0.98 for the neural network); there the selected normalization stays within 0.2 points of the best fixed normalization for both architectures.

\providecommand{\bestregret}[1]{\textbf{#1}}
\providecommand{\bestregret}[1]{\textbf{#1}}
\begin{table}[ht]
  \centering
  \caption{Test percent regret in fractional knapsack with predicted resource requirements under the
    covariate-ratio model (random forests) and the partial-use model (neural network), by capacity (share of total resource requirements) and normalization
    $w\propto(p,1-p)$, mean over 100 repetitions. Sel.: normalization selected by the procedure of this appendix,
    with the median selected $p$ in the last column. Bold = lowest mean among the fixed normalizations. Standard
    errors range from 0.01 to 0.57 for forests and from 0.01 to 0.29 for the neural network, and are largest at the
    tightest capacities.}
  \label{tab:select_w_full}
  \footnotesize
  \setlength{\tabcolsep}{2.5pt}
  \begin{tabular}{@{}lccccccccccc|cc@{}}
    \toprule
    & \multicolumn{11}{c|}{Fixed $p$} & & \\
    Capacity & 0 & 0.05 & 0.1 & 0.2 & 0.35 & 0.5 & 0.65 & 0.8 & 0.9 & 0.95 & 1 & Sel. & $p$ \\
    \midrule
    \multicolumn{14}{@{}l}{\emph{Random forest}} \\
    2\% & 37.97 & \bestregret{37.60} & 38.22 & 39.12 & 39.69 & 39.56 & 40.27 & 41.10 & 41.70 & 42.19 & 42.77 & 37.96 & 0.00 \\
    5\% & \bestregret{22.27} & 22.49 & 23.11 & 23.01 & 23.76 & 24.30 & 24.87 & 25.92 & 26.95 & 27.50 & 28.57 & 22.58 & 0.06 \\
    10\% & 13.37 & 12.96 & \bestregret{12.84} & 12.85 & 13.47 & 13.74 & 14.52 & 14.96 & 15.93 & 16.32 & 17.49 & 12.85 & 0.21 \\
    25\% & 7.00 & 6.91 & 6.82 & 6.56 & 6.34 & 5.85 & \bestregret{5.29} & 5.42 & 6.05 & 6.17 & 6.59 & 5.35 & 0.63 \\
    50\% & 2.49 & 2.48 & 2.48 & 2.43 & 2.42 & 2.36 & \bestregret{2.29} & 2.33 & 2.42 & 2.34 & 2.50 & 2.40 & 0.92 \\
    75\% & 0.53 & 0.52 & 0.52 & 0.52 & 0.52 & \bestregret{0.51} & 0.52 & \bestregret{0.51} & 0.54 & 0.59 & 0.81 & 0.68 & 0.99 \\
    \midrule
    \multicolumn{14}{@{}l}{\emph{Neural network, partial-use model}} \\
    2\% & 14.92 & 14.89 & 14.86 & 14.93 & 14.81 & 14.79 & \bestregret{14.73} & 14.89 & 14.86 & 14.89 & 14.80 & 14.87 & 0.00 \\
    5\% & 7.07 & 7.09 & 7.03 & 7.06 & \bestregret{6.97} & 7.02 & 7.04 & 7.05 & 7.01 & 7.12 & 7.01 & 7.08 & 0.00 \\
    10\% & 3.80 & 3.79 & 3.77 & 3.78 & \bestregret{3.76} & \bestregret{3.76} & 3.80 & 3.77 & 3.77 & 3.80 & \bestregret{3.76} & 3.81 & 0.00 \\
    25\% & \bestregret{1.59} & 1.60 & \bestregret{1.59} & \bestregret{1.59} & 1.60 & 1.60 & \bestregret{1.59} & 1.61 & 1.60 & 1.61 & \bestregret{1.59} & 1.59 & 0.00 \\
    50\% & 0.76 & 0.76 & 0.77 & 0.76 & 0.76 & 0.76 & 0.76 & \bestregret{0.75} & 0.77 & 0.76 & 0.77 & 0.76 & 0.55 \\
    75\% & \bestregret{0.34} & \bestregret{0.34} & \bestregret{0.34} & \bestregret{0.34} & \bestregret{0.34} & \bestregret{0.34} & \bestregret{0.34} & \bestregret{0.34} & \bestregret{0.34} & \bestregret{0.34} & \bestregret{0.34} & 0.34 & 0.98 \\
    \bottomrule
  \end{tabular}
\end{table}

\paragraph{Robustness to the kernel.} We repeat the forest experiment with the kernel of Step~2 replaced by each of 100 alternatives, combining five margins, five shapes, and four widths.
With $\hat q=(1,-\hat\lambda)$, the margins are the log ratio $\log\bigl(y_{i1}/(\hat\lambda y_{i2})\bigr)$; the scale-free margin of Step~2; the standardized margin $\hat q^\top y_i/(y_{i1}^2+\hat\lambda^2y_{i2}^2)^{1/2}$; the signed distance from the threshold in shares of total resource requirement, after ordering items by $y_{i1}/y_{i2}$; and the raw margin $\hat q^\top y_i$.
The shapes are Gaussian, Laplace, box, Epanechnikov, and Cauchy, and the width is set so that the weights have effective sample size 2\%, 5\%, 10\%, or 25\% of the training items.
For each kernel and capacity, a forest is fitted for each distinct selected value of $p$, rounded to steps of 0.01 in $\log\big(p/(1-p)\big)$.
Table~\ref{tab:kernel_robustness} shows that the procedure is insensitive to the kernel: at every capacity, mean regret varies by less than 1.1 percentage points across the 100 kernels, and no single margin, shape, or width changes mean regret by more than 0.40 points. Even the worst kernel outperforms uniform normalization at every capacity up to 25\% and is within 0.92 points of the best fixed normalization in hindsight.

\begin{table}[ht]
  \centering
  \caption{Sensitivity of the selected normalization to the boundary kernel (random forests, covariate-ratio model):
    test percent regret by capacity, mean over 100 repetitions. Current: the kernel of Step~2. Kernels: best, median
    and worst mean regret among the 100 kernels (5 margins $\times$ 5 shapes $\times$ 4 widths). Fixed $p$: best
    in hindsight and uniform ($p=0.5$) among the eleven fixed normalizations. Last column: worst kernel minus
    best fixed normalization, in percentage points.}
  \label{tab:kernel_robustness}
  \small
  \setlength{\tabcolsep}{4pt}
  \begin{tabular}{@{}lcccccccc@{}}
    \toprule
    & & \multicolumn{3}{c}{Kernels} & \multicolumn{2}{c}{Fixed $p$} & \\
    \cmidrule(lr){3-5}\cmidrule(lr){6-7}
    Capacity & Current & Best & Median & Worst & Best & Uniform & Worst kernel $-$ best fixed \\
    \midrule
    2\%  & 37.96 & 37.63 & 37.93 & 38.24 & 37.60 & 39.56 & $+$0.63 \\
    5\%  & 22.57 & 22.15 & 22.94 & 23.18 & 22.27 & 24.30 & $+$0.91 \\
    10\% & 12.87 & 12.77 & 13.13 & 13.37 & 12.84 & 13.74 & $+$0.54 \\
    25\% & 5.37  & 5.25  & 5.36  & 5.46  & 5.29  & 5.85  & $+$0.17 \\
    50\% & 2.41  & 2.36  & 2.42  & 2.43  & 2.29  & 2.36  & $+$0.13 \\
    75\% & 0.68  & 0.67  & 0.68  & 0.73  & 0.51  & 0.51  & $+$0.22 \\
    \bottomrule
  \end{tabular}
\end{table}

\section{Additional Details for Synthetic Allocation Experiments}
\label{appdx:synthetic_experiments}

\subsection{Data-Generating Processes and Allocation Problems}
\label{appdx:synthetic_dgp}

We provide the data-generating processes and allocation formulations used in Section~\ref{subsec:synthetic_experiments}. Each repetition contains 2,560 independently generated observations, with 2,048 used for training and 512 held out for evaluation. Reward and resource coordinates are normalized to have unit means, and results are averaged over 100 independent repetitions.

\paragraph{Partial-use model.}

The features $X\in[-1,1]^6$ are drawn uniformly. Each item has a scale $S$, a utilization $U$, and reward coefficients $A$ and $B$, and
\begin{equation}
\label{eq:partial_use_dgp}
\begin{aligned}
C&=SU,\\
R&=S(AU+B),
\end{aligned}
\end{equation}
where $A=1+0.8X_1$, $B=0.25(1+0.8X_2)$, $S=\bar S(X)\exp(Z-\tfrac12)$ with $\bar S(x)=\exp\bigl(3(x_3x_4+\sin x_5)\bigr)/\kappa$, and $\kappa$ is the constant that gives $\expec[S]=1$. $Z\sim\mathcal N(0,1)$ and $U$, which equals 0.2 with probability 0.1 and 1 otherwise, are independent of each other and of $X$. The feature $X_6$ does not affect either outcome.

The scale determines the magnitude of both outcomes, and the coefficients determine their composition. Outcome magnitudes are heavy-tailed: the largest 1\% of items account for about 30\% of total resource requirements. The log-scale noise $Z$ leaves the reward-resource ratio unchanged. The realized ratio $R/C=A+B/U$ depends on the utilization draw. The ratio of expected outcomes, $\expec[R\mid X]/\expec[C\mid X]=A+B/\expec[U]$, then differs from the expected ratio $\expec[R/C\mid X]=A+B\,\expec[1/U]$ by $B\bigl(\expec[1/U]-1/\expec[U]\bigr)\approx0.31B$, which varies across items. Allocation depends on the former, whereas a loss on the realized ratio targets the latter.

\paragraph{Covariate-ratio model.}

The features $X\in[0,1]^6$ are drawn uniformly, and resource requirements and rewards are generated by
\begin{equation}
\label{eq:covariate_ratio_dgp}
\begin{aligned}
C&=\exp\bigl(2g(X_1,X_2)\bigr),\\
R&=C\exp\bigl(2h(X_3,X_4)+0.6\,\varepsilon\bigr),
\end{aligned}
\end{equation}
where $\varepsilon\sim\mathcal N(0,1)$ is independent of $X$. The functions
\[
g(x_1,x_2)=\sin(2\pi x_1)+3(x_2-\tfrac12)^2,
\qquad
h(x_3,x_4)=\sin(\pi x_3)+x_4
\]
are each standardized to have mean zero and unit variance within the repetition. The features $X_5$ and $X_6$ are irrelevant. In this model, different covariates determine the magnitude of resource requirements and the reward-resource ratio.

In the covariate-ratio model, the learner observes noisy resource requirements
\[
\tilde C=C\exp(0.3\,\xi-0.045),
\]
where $\xi\sim\mathcal N(0,1)$ is independent of $X$ and $\varepsilon$. The noise satisfies $\expec[\tilde C\mid X]=\expec[C\mid X]$, while introducing variability in realized resource consumption. Allocations are evaluated using these realized requirements. In the partial-use model, resource requirements are already random given $X$, and no further noise is added.

\paragraph{Allocation problems with predicted resource requirements.}

We evaluate the first two data-generating processes through Lagrangian selection and fractional knapsack. The Lagrangian problem is
\begin{equation}
\label{eq:lagrangian_experiment}
\max_{h_i\in[0,1]}\ \sum_{i=1}^{n}h_i(R_i-\lambda C_i),
\end{equation}
where $\lambda>0$ is set using the held-out observations. In the covariate-ratio model, it is selected so that the oracle admits approximately 25\% of them. In the partial-use model, it is selected so that approximately 25\% of them have positive expected net value $\expec[R-\lambda C\mid X]$, computed from the conditional means of the data-generating process. The decision-maker selects items whose expected reward exceeds their resource cost under the prevailing penalty.

The fractional knapsack problem is
\begin{equation}
\label{eq:knapsack_experiment}
\begin{aligned}
\max_{0\le h_i\le1}\ & \sum_{i=1}^{n}R_i h_i\\
\text{s.t.}\ & \sum_{i=1}^{n}C_i h_i\le\bar C,
\end{aligned}
\end{equation}
with capacity $\bar C=0.25\sum_i C_i$. Items are ranked by their predicted reward per unit of resource requirement, $\hat R_i/\hat C_i$, and allocated in decreasing order until capacity is exhausted. Realized resource requirements determine actual capacity consumption, with the final item potentially allocated fractionally. Thus, predicted resource requirements affect the ranking of items, while the allocation remains feasible under realized consumption.

\paragraph{Sinusoidal model.}

We also consider fractional knapsack with known resource requirements, allowing comparison with decision-focused learning methods developed for optimization problems with fixed feasible regions. The sinusoidal model is adapted from \citet{investigate_fractional}, with features $X\in[0,2\pi]^2$ drawn uniformly and resource requirements $C$ drawn uniformly from $\{3,4,\ldots,8\}$. Rewards are generated by
\begin{equation}
\label{eq:sinusoidal_ratio_dgp}
\begin{aligned}
R&=C\rho,\\
\rho&=\bigl[1+\sin(X_1)\sin(X_2)\bigr]U,
\end{aligned}
\end{equation}
where $U\sim\mathrm{Unif}([1,5])$ is independent of $X$ and $C$. Relative to the original formulation, we express the features in radians and draw resource requirements from a wider range. The nonlinear reward-resource ratio depends on the observed features, while the independent multiplicative component introduces variation that cannot be predicted from those features.

\paragraph{Polynomial model.}

The polynomial model follows \citet{elmachtoub2022smart}. Features $X\sim\mathcal N(0,I_5)$ are Gaussian, and coefficients $\beta\in\{0,1\}^5$ have independent $\mathrm{Bernoulli}(1/2)$ entries drawn once per repetition. Resource requirements $C$ are drawn uniformly from $\{3,4,\ldots,8\}$, and rewards are generated by
\begin{equation}
\label{eq:polynomial_dgp}
R=\Bigl[\bigl(\beta^\top X/\sqrt5+3\bigr)^8+1\Bigr]\varepsilon,
\end{equation}
where $\varepsilon\sim\mathrm{Unif}([0.25,1.75])$ is independent of $X$. Both the sinusoidal and polynomial models are evaluated using fractional knapsack with known resource requirements, with predictive methods estimating rewards while the optimizer observes the true resource requirements.

\subsection{Training and Benchmark Specifications}
\label{appdx:synthetic_training}

All methods use the same predictive architecture to isolate differences attributable to the training objective. A fully connected neural network with two hidden layers of 32 leaky ReLU units maps the observed features to two outputs, which are exponentiated so that predicted rewards and resource requirements are positive. Models are trained with AdamW for 500 epochs using mini-batches of 512 observations. Within each repetition, all methods use identical initial weights and mini-batch sequences.

Each method is trained on a random 80\% of the training observations, and the remaining 20\% are held out for model selection and calibration. After every epoch, we evaluate the method's own training loss on the held-out observations and retain the network from the epoch with the lowest value, considering epochs 10 to 500. Every method is thus selected by the criterion it is trained to minimize. For LODL and DAML, the held-out loss uses surrogates and sample weights constructed for the held-out observations in the same way as for the training observations, and DAML's weights are computed from an MSE model selected in the same way. The retained network gives the uncalibrated predictions. Calibration fits an isotonic regression of the realized ratio $R_i/C_i$ on the predicted ratio $\hat R_i/\hat C_i$ over the held-out observations, weighted by $C_i$, with $\hat C_i=C_i$ when resource requirements are known. Each fitted value is therefore a ratio of aggregate rewards to aggregate resource requirements among items with similar predictions. Without the weights, the regression would approximate $\expec[R/C\mid\hat R/\hat C]$, which can exceed $\lambda$ even when the expected net value $\expec[R-\lambda C\mid\hat R/\hat C]$ is negative. In Lagrangian selection, an item is selected when its calibrated ratio exceeds $\lambda$. In fractional knapsack, the calibrated ratio is nondecreasing in the predicted ratio, and ties within each isotonic block are broken by the predicted ratio, so calibration leaves the ranking and the resulting allocation unchanged.

We evaluate \nmse with the fixed normalization $w\propto(1,1)$ and with $w$ selected separately for each repetition using the training outcomes and the procedure in Appendix~\ref{appdx:sensitivity_analysis}. The selected normalization emphasizes differences in reward-resource compositions near the relevant allocation threshold.

The benchmark methods include conventional MSE, RatioMSE \citep{investigate_fractional}, and the decision-focused learning methods SPO+ \citep{elmachtoub2022smart}, QPTL \citep{wilder2019QPTL}, LODL \citep{shah2022_lodl}, DGL \citep{paulson2025dual}, and DAML \citep{chung2026_daml}, wherever their training objectives are applicable. RatioMSE minimizes the squared error of the predicted reward-resource ratio, corresponding to the limiting normalization $w\to(0,1)$ without the weighting by $w^\top y$ used in \nmse. LODL uses its directed quadratic surrogate. The main hyperparameter of each decision-focused method, namely the perturbation scales of LODL and DAML, the temperature of DGL, and the regularization weight of QPTL, is selected separately for each problem from three values, using uncalibrated models in development repetitions excluded from the reported evaluation results. The candidate values are $\{0.02,0.2,2\}$ for the LODL perturbation scale and $\{0.05,0.2,1\}$ for the DAML perturbation scale, both on the unit-mean outcome scale, $\{0.03,0.1,0.3\}$ for the DGL temperature, as a multiple of the standard deviation of the realized net values, and $\{0.001,0.01,0.1\}$ for the QPTL regularization weight; DGL also includes an MSE term with weight 0.001.

SPO+, QPTL, and DGL require a known feasible region and are therefore excluded from fractional knapsack problems with predicted resource requirements. For problems with known resource requirements, the observed resource requirement $C_i$ is included among the features of every method, and all methods predict rewards only and rank items by $\hat R_i/C_i$. The same data splits, predictive architecture, and training conditions are used across methods wherever applicable.

\subsection{Results without Calibration}
\label{appdx:synthetic_uncalibrated}

Table~\ref{tab:results_knapsack_grid_uncal} reports test regret for the models of Table~\ref{tab:results_knapsack_grid} evaluated on their predictions before calibration. In fractional knapsack the results coincide with those of Table~\ref{tab:results_knapsack_grid}, since calibration leaves every allocation unchanged.

\providecommand{\bestregret}[1]{\textbf{#1}}
\begin{table}[ht]
  \centering
  \caption{Synthetic allocation experiments without calibration: test percent regret, mean (standard error) over 100
    repetitions, for the models of Table~\ref{tab:results_knapsack_grid} evaluated on their predictions before
    calibration. Bold: lowest mean in each column.}
  \label{tab:results_knapsack_grid_uncal}
  \small
  \setlength{\tabcolsep}{3.5pt}
  \begin{tabular}{@{}lcccccc@{}}
    \toprule
    & \multicolumn{2}{c}{Lagrangian} & \multicolumn{2}{c}{Knapsack, predicted $C$} & \multicolumn{2}{c}{Knapsack, known $C$} \\
    \cmidrule(lr){2-3}\cmidrule(lr){4-5}\cmidrule(lr){6-7}
    Method & Part. & Cov. & Part. & Cov. & Sin. & Poly. \\
    \midrule
    \nmse$(\tfrac12,\tfrac12)$ & 14.3 (1.0) & 5.6 (0.3) & \bestregret{1.8} (0.1) & \bestregret{4.3} (0.3) & 16.7 (0.2) & \bestregret{3.3} (0.3) \\
    \nmse (selected $w$) & \bestregret{13.8} (0.9) & \bestregret{5.1} (0.3) & \bestregret{1.8} (0.1) & \bestregret{4.3} (0.3) & \bestregret{16.2} (0.2) & \bestregret{3.3} (0.3) \\
    RatioMSE & 19.6 (1.2) & 8.8 (0.5) & \bestregret{1.8} (0.1) & 6.4 (0.4) & \bestregret{16.2} (0.2) & 3.8 (0.3) \\
    MSE & 62.6 (6.5) & 12.1 (0.6) & 5.3 (0.5) & 8.5 (0.4) & 16.4 (0.2) & 3.7 (0.3) \\
    SPO+ & 15.7 (1.1) & 5.4 (0.3) & -- & -- & 17.2 (0.2) & 3.4 (0.3) \\
    QPTL & 100.4 (6.5) & 55.3 (4.2) & -- & -- & 25.5 (0.7) & 3.7 (0.4) \\
    DGL & 14.2 (0.8) & 6.5 (0.4) & -- & -- & 22.6 (0.4) & 3.5 (0.4) \\
    DAML & 64.3 (4.1) & 12.1 (0.8) & 7.3 (0.5) & 8.1 (0.5) & 17.0 (0.2) & 3.5 (0.3) \\
    LODL & 25.8 (1.7) & 9.1 (0.5) & 3.9 (0.3) & 6.9 (0.4) & 16.8 (0.2) & 3.4 (0.3) \\
    \bottomrule
  \end{tabular}
\end{table}

\subsection{Isolating the Effect of Normalization}
\label{appdx:synthetic_mechanism}

To separate the contribution of normalization from simpler adjustments of the outcome scales, we compare \nmse with three additional losses in Lagrangian selection under the partial-use model~\eqref{eq:partial_use_dgp}, with the setup of Table~\ref{tab:results_knapsack_grid}. Standardized MSE weights the squared error of each outcome by the inverse of its sample variance over the training observations. Tuned weighted MSE uses weights proportional to $(\omega/s_r^2,(1-\omega)/s_c^2)$, where $s_r^2$ and $s_c^2$ denote these variances and $\omega\in\{0.1,0.25,0.5,0.75,0.9\}$ is selected by regret on the held-out 20\% of the training observations, separately for the uncalibrated and the calibrated models of Appendix~\ref{appdx:synthetic_training}. Unweighted \nmse removes the factor $w^\top y$ from~\eqref{eq:nmse_loss_fn} and minimizes $\|y/(w^\top y)-\tilde a/(w^\top\tilde a)\|^2$ with $w\propto(1,1)$. Its population minimizer is the conditional expectation of the normalized outcome, $\expec[Y/(w^\top Y)\mid X]$, whereas \nmse targets the normalized conditional expectation, $\expec[Y\mid X]/(w^\top\expec[Y\mid X])$. RatioMSE corresponds to unweighted \nmse in the limit $w\to(0,1)$. Table~\ref{tab:results_mechanism} reports regret for the uncalibrated and calibrated models of Appendix~\ref{appdx:synthetic_training}.

Neither standardization nor tuned weights bring MSE close to \nmse. With and without calibration, the three MSE variants have higher regret than \nmse with uniform normalization, by 24 to 48 percentage points. Tuning the weights improves on standardization by 8 to 16 percentage points but leaves regret more than 23 points above \nmse, and the selected $\omega$ varies widely across repetitions. The improvement of \nmse over MSE therefore stems from the normalization rather than from the relative scale of the two outcomes.

The weighting by $w^\top y$ matters most when no calibration corrects the level of the predicted ratio. Without calibration, unweighted \nmse has 15.8\% regret and RatioMSE 19.6\%, compared with 14.3\% for \nmse. After calibration, which adjusts the level of the predicted ratio, the three losses are within 1.8 percentage points of one another.

\providecommand{\bestregret}[1]{\textbf{#1}}
\begin{table}[htbp!]
  \centering
  \caption{Lagrangian selection under the partial-use model: test percent regret of \nmse and alternative losses, mean (standard error) over 100 repetitions.}
  \label{tab:results_mechanism}
  \small
  \begin{tabular}{@{}lcc@{}}
    \toprule
    Loss & Uncalibrated & Calibrated \\
    \midrule
    MSE & 62.6 (6.5) & 44.9 (3.0) \\
    Standardized MSE & 58.8 (4.8) & 46.1 (2.6) \\
    Tuned weighted MSE & 42.4 (2.9) & 38.5 (2.3) \\
    RatioMSE & 19.6 (1.2) & 16.5 (1.0) \\
    Unweighted \nmse & 15.8 (0.9) & 15.7 (1.0) \\
    \nmse $(\tfrac12,\tfrac12)$ & 14.3 (1.0) & 14.7 (1.0) \\
    \nmse (selected $w$) & \bestregret{13.8} (0.9) & \bestregret{14.4} (0.9) \\
    \bottomrule
  \end{tabular}
\end{table}

\section{Additional Details for the ICU Allocation Experiments}
\label{appdx:icu_experiments}

\subsection{Cohort Construction and Evaluation}
\label{appdx:icu_cohort}

We construct the retrospective ICU allocation benchmark using MIMIC-IV \citep{PhysioNet-mimiciv-3.1}. The clinical value associated with each admission is represented by the percentile rank of the Oxford Acute Severity of Illness Score (OASIS), while ICU length of stay provides the corresponding resource requirement. The predictive features are age, gender, admission type, admission location, insurance, and the time from hospital admission to ICU admission, together with the minimum and maximum heart rate, mean blood pressure, respiratory rate, temperature, and oxygen saturation, the minimum Glasgow Coma Scale, the urine output, and an indicator of invasive ventilation, all recorded in the first two hours after ICU admission. OASIS is computed from measurements over the first day of the ICU stay, several of which overlap with these features, and its percentile rank is taken over the full cohort. Length of stay is measured in days.

We exclude records with missing or nonpositive ICU lengths of stay, resulting in 94,444 eligible stays. The experiments use 100-fold cross-validation, with approximately 945 stays in each held-out fold. Folds are formed at the level of ICU stays, so repeat stays of the same patient can appear in both training and evaluation folds. Missing measurements are imputed by their cohort medians, which involve no outcome information, except urine output and ventilation, which are set to zero when unrecorded.

Each held-out fold defines an allocation instance under~\eqref{eq:mgkk_experiment_objective}. We consider hospitals with $N\in\{10,20,50\}$ beds and three arrival rates for each bed configuration. The arrival rates are calibrated using the full cohort so that the oracle admits approximately 1\%, 10\%, and 50\% of patients. These nine settings represent different levels of congestion, with admission value adjusted for the blocking probability induced by aggregate resource consumption.

\subsection{Predictive Models and Hyperparameter Selection}
\label{appdx:icu_training}

All predictive methods use random forests containing 100 regression trees, each grown on a bootstrap sample with a minimum of 20 ICU stays per leaf. Each method uses its corresponding prediction loss as the split criterion, while terminal leaves store the average reward-resource vector of their training observations. This common architecture isolates the contribution of the training objective to downstream allocation performance.

For \nmse, we evaluate both a fixed normalization $w\propto(1,1)$ and a normalization selected using the procedure in Appendix~\ref{appdx:sensitivity_analysis}. For the fixed normalization, reward and resource outcomes are rescaled to unit means during training, while allocation decisions and regret are evaluated using the original outcome units. The selected-normalization variant uses the allocation-specific normalization obtained from the corresponding selection procedure.

For the decision-focused benchmarks, DAML's sample weights and LODL's local quadratic surrogates enter the forest-growing procedure through weighted and quadratic split criteria, respectively. Their perturbation scales are expressed in units of the standard deviation of each outcome and are selected on a separate random split of the cohort. A single hyperparameter value is chosen for each method and used across all nine allocation settings. SPO+, QPTL, and DGL are excluded because their training formulations require gradient-based learning and/or a linear optimization objective that is incompatible with the forest-based nonlinear congestion benchmark.

Predictions are calibrated on out-of-bag observations \citep{bostrom2008calibrating,johansson2014regression}. Each training stay is predicted by the trees whose bootstrap samples exclude it, on average about 37 of the 100 trees. An isotonic regression of the realized ratio $R_i/C_i$ on the logarithm of the predicted ratio $\hat R_i/\hat C_i$, weighted by $C_i$, calibrates the predicted ratio, and an isotonic regression of $C_i$ on $\hat C_i$ calibrates the predicted resource requirement; the calibrated reward is their product. Both maps are nondecreasing, and ties within each isotonic block are broken by the predicted ratio, so calibration preserves the ranking of patients by predicted ratio and changes only the predicted totals that determine how many patients are admitted. Each forest is calibrated once, and the same maps are used in every allocation setting in which it is evaluated.

All methods use the same cross-validation folds and forest specifications. For each fold, conventional MSE and \nmse with fixed normalization require only one fitted model for all nine allocation settings. The selected-normalization variant, DAML, and LODL are trained separately for each setting. This difference reflects the dependence of their training objectives on the specific allocation problem.

\subsection{Evaluation of Allocation Performance}
\label{appdx:icu_evaluation}

For each held-out fold, predictions of clinical value and ICU length of stay are used to optimize~\eqref{eq:mgkk_experiment_objective}. The resulting admission policy is evaluated using the observed outcomes, with percentage regret computed relative to an oracle that optimizes the same objective using the realized clinical values and resource requirements, following~\eqref{eq:experiment_percent_regret}.

The evaluation uses the same held-out observations for all predictive methods, allowing comparisons across matched allocation instances. Results are aggregated over the 100 folds for each combination of bed capacity and arrival rate. The nine settings also allow us to examine how prediction losses perform as congestion changes, while the use of the same underlying cohort keeps the clinical prediction problem fixed.

\subsection{Results without Calibration}
\label{appdx:icu_uncalibrated}

Table~\ref{tab:results_mimic_uncal} reports the regret of the same forests before calibration. Calibration changes the regret of every method by at most 1.6 percentage points.

\providecommand{\bestregret}[1]{\textbf{#1}}
\begin{table}[htbp!]
  \centering
  \caption{MIMIC-IV ICU admission under Example~\ref{ex:queue}: test percent regret before calibration, \\ mean (standard error) over 100 cross-validation folds. \\ Bold: lowest mean in each row.}
  \label{tab:results_mimic_uncal}
  \small
  \setlength{\tabcolsep}{3.5pt}
  \begin{tabular}{@{}ccccccc@{}}
    \toprule
    & & \multicolumn{2}{c}{\nmse} & & & \\
    \cmidrule(lr){3-4}
    $N$ & Admitted & selected $w$ & $(\tfrac12,\tfrac12)$ & MSE & DAML & LODL \\
    \midrule
    10 & 1\% & \bestregret{82.3} (0.8) & 84.0 (0.7) & 85.4 (0.6) & 86.5 (0.5) & 83.7 (0.8) \\
    & 10\% & \bestregret{68.9} (0.5) & 69.1 (0.5) & 69.9 (0.4) & 70.1 (0.5) & 72.7 (0.5) \\
    & 50\% & \bestregret{42.1} (0.3) & 42.2 (0.3) & 43.2 (0.3) & 43.2 (0.3) & 44.0 (0.3) \\
    \midrule
    20 & 1\% & \bestregret{82.2} (0.7) & 84.2 (0.7) & 86.0 (0.6) & 86.0 (0.5) & 84.9 (0.7) \\
    & 10\% & 69.7 (0.5) & \bestregret{69.5} (0.5) & 70.6 (0.5) & 70.4 (0.4) & 72.7 (0.5) \\
    & 50\% & \bestregret{43.3} (0.3) & 43.4 (0.3) & 44.2 (0.3) & 44.6 (0.3) & 44.9 (0.3) \\
    \midrule
    50 & 1\% & \bestregret{83.0} (0.7) & 84.5 (0.7) & 86.5 (0.5) & 86.2 (0.5) & 85.0 (0.6) \\
    & 10\% & \bestregret{70.0} (0.5) & 70.2 (0.5) & 71.2 (0.5) & 71.0 (0.4) & 74.5 (0.4) \\
    & 50\% & 44.5 (0.4) & \bestregret{44.4} (0.4) & 45.4 (0.3) & 45.6 (0.4) & 46.1 (0.3) \\
    \bottomrule
  \end{tabular}
\end{table}

\end{APPENDICES}

\end{document}